\documentclass{siamart250211}

\usepackage{amsfonts,amssymb,graphicx,upgreek}
\usepackage[normal]{subfigure}
\usepackage{placeins}

\renewcommand{\eqref}[1]{(\ref{#1})}
\newcommand{\eps}{{\displaystyle \varepsilon}}
\newcommand{\bsub}{\begin{subequations}}
\newcommand{\esub}{\end{subequations}$\!$}

\newcommand{\bolde}{\boldsymbol{\eta}}
\newcommand{\bxi}{\boldsymbol{\xi}}
\newcommand{\dd}{\mbox{d}}

\newcommand{\br}{{\mathbf r}}

\headers{First-passage times for chaperone-assisted protein delivery}{R. Erban and A. E. Lindsay}

\title{First-passage times for chaperone-assisted protein delivery}

\author{Radek Erban\thanks{Mathematical Institute, University of Oxford, Radcliffe Observatory Quarter, Woodstock Road, Oxford, OX2 6GG, United Kingdom (\email{radek.erban@maths.ox.ac.uk}).}
\and Alan E. Lindsay\thanks{Department of Applied and Computational Mathematics \& Statistics, University of Notre Dame, Notre Dame, Indiana, 46556, USA, and NSF--Simons National Institute for Theory and Mathematics in Biology (NITMB), 875 N.~Michigan Avenue, Suite 3500, Chicago, Illinois, 60611, USA (\email{a.lindsay@nd.edu}).}}

\begin{document}

\maketitle

\begin{abstract}
Molecular chaperones are proteins that bind to client proteins to stabilise them or modify their properties in order to facilitate their proper function. The mobility of the resulting complex depends on the relative sizes of the chaperone and its client protein, which can vary considerably across biological systems. Mean first-passage-time theory for chaperone-mediated protein delivery to target sites in cellular environments is developed by modelling the complex as a dimer consisting of two particles, a protein $P$ and a molecular chaperone $C$, connected by a harmonic spring. The effectiveness of chaperone-assisted transport is investigated as a function of (i) the size of the chaperone $C$, (ii)~the strength of the bond between $P$ and $C$, and (iii) the affinity of the chaperone $C$ for the target site. In one dimension, we find numerically that a chaperone with no affinity for the target slows delivery, and for sufficiently small chaperones the delivery time is maximised at an intermediate bond strength. Binding of the chaperone to the target accelerates delivery compared with a non-binding chaperone, with an optimal bond strength unless the chaperone is much larger than the protein, and the delivery time decreases monotonically with the affinity. In two dimensions, we formulate the narrow escape problem for the dimer and show that the delivery time to a small boundary target interpolates between the classical narrow escape time of a single particle, for a strong bond, and a time that grows inversely with the bond strength. Analytical results are confirmed by numerical computations.
\end{abstract}



\section{Introduction}

\label{sec1}

\begin{figure}[t]
\resizebox{\textwidth}{!}{\begin{minipage}{144mm}
\includegraphics[width = 0.7\textwidth]{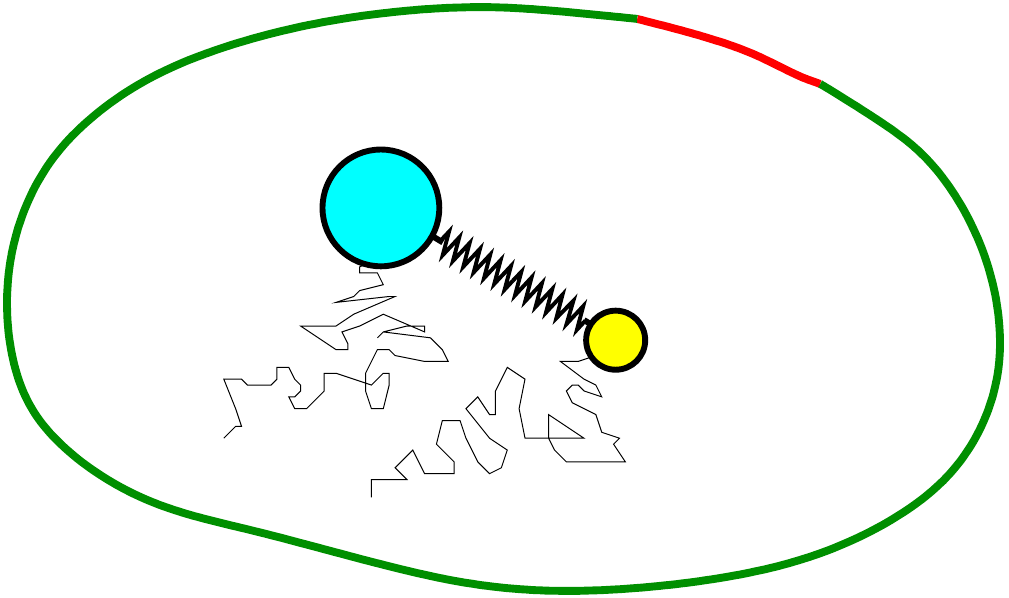}
\vskip -6.2cm
\hskip 7cm
target $B = \partial \Omega_\varepsilon$
\vskip 0.1mm
\hskip 7.9 cm
($k_b$, $k_u$)
\vskip 9mm
\hskip 1.3cm cargo protein 
\vskip -0.1 mm
\hskip 1.8cm ($D_{\!p}$, $\sigma_p$)
\vskip -5.7mm
\hskip 3.65cm
$P$
\vskip 0.1mm
\hskip 5.3cm
$k$
\vskip 4.5mm
\hskip 6.02cm
$C$
\vskip -0.5mm
\hskip 6.4cm
chaperone
\vskip -0.1mm
\hskip 6.45 cm ($D_c$, $\sigma_c$)
\vskip -3cm
\hskip 10.9cm $\displaystyle \kappa=\frac{k}{k_{\mathrm{B}}T}$
\hfill (\ref{defkappa})
\vskip 1mm
\hskip 10.9cm $\displaystyle \gamma = \frac{\sigma_c}{\sigma_p} = \frac{D_{\!p}}{D_c} $
\hfill (\ref{gammadef}) 
\vskip 1mm
\hskip 10.64cm $\displaystyle K_a = \frac{k_b}{k_u}$
\hfill (\ref{affKa})
\vspace*{2.3cm}\null
\end{minipage}}
\caption{Schematic of chaperone-assisted cargo delivery in two spatial dimensions. A cargo protein $(P)$ with diffusivity $D_{\!p}$ is bound to a chaperone molecule $(C)$ with diffusivity $D_c$. The parameter~$\kappa$, given by~$(\ref{defkappa})$, describes the scaled strength of the bond between the protein and the chaperone~$(k).$ The resulting molecule searches for a target site, which is a small portion of the boundary, denoted $B = \partial\Omega_{\eps}$ (highlighted in red), while we have reflective boundary conditions on the remaining part $\partial \Omega \setminus B$ of the boundary (denoted in green). We note that in the one-dimensional case we consider the domain $\Omega$ to be the interval $[0,L]$, where the endpoint $0$ is the target site $B$ and the endpoint $L$ is a reflecting boundary. The ratio of diffusion constants is the second control parameter $\gamma$,  defined by~$(\ref{gammadef})$, while the affinity of chaperone to boundary region $B$ is described by the third control parameter $K_a$, given by~$(\ref{affKa})$.
\label{fig:IntroChaperones}}
\end{figure}

Molecular chaperones bind to client proteins and modulate their properties, helping to maintain protein stability and function in cellular processes. They assist protein folding, suppress aggregation, and participate in the quality control and degradation of misfolded proteins~\cite{Adriaenssens:2023:SHP,Freilich:2018:PPI,Freeman:2019:NMC}. In transport between the cytoplasm and the nucleus, chaperones such as Hsp90 and Hsp70 associate with cargo proteins and contribute to transport through the nuclear pore complex~\cite{Piwien-Pilipuk:2010:NPC}. Chaperones also participate in pathways associated with antigen presentation and immune recognition~\cite{Basu:2001:HSP}. More generally, reactions between molecules linked by flexible tethers arise in cellular signalling networks~\cite{Allard:2026:TSP}.

The sizes and mobilities of chaperones and their client proteins can vary substantially. Members of the heat-shock-protein family include small heat shock proteins with subunits of approximately $12$--$43$~kDa and larger chaperones with molecular masses of approximately $50$--$100$~kDa, while client proteins span a broad range of sizes~\cite{Narberhaus:2002:HSP,Lindquist:2010:HSP,Bolton:2011:HSP}. The diffusivity of a protein--chaperone complex is influenced by the hydrodynamic sizes and interactions of its constituents, rather than by their molecular masses alone. Accordingly, the coupled dynamics of a client protein and its chaperone may differ significantly from those of the unbound protein. Our aim is to understand how this coupling affects delivery to a target site.

First-passage-time (FPT) theory provides a framework for quantifying the timescales of search and transport processes~\cite{CHOU2014,grebenkov2024target,Newby2013,Schuss2014}. Applications range from ecological searches and animal movement~\cite{FAUCHALD2003,MCKENZIE2009,LECORRE2008,LECORRE2014,Stepien2020,HLDM2025} to molecular arrival events that initiate biochemical reactions or cellular signalling~\cite{Fok2009,BERNOFF2023,Lawley2023,Miles2020,ABNH2023}. The FPT distribution describes both typical arrivals and rare, unusually rapid or slow events~\cite{Lawley2020SL,LB2020}. A widely used summary is the \emph{mean first-passage time} (MFPT), the expected time to first reach a prescribed target~\cite{REDNER2001}. For a single diffusing particle, MFPTs depend on the geometry of the domain, the size and location of the target, and the particle dynamics; small-target and narrow-escape problems have consequently received extensive attention~\cite{Ward:2010:NEP,Cheviakov:2010:AAM,Lindsay2015,Venu2015,GREBENKOV2016,BressloffSchumm2022,BL2018,LBW2017,lindsay2024KMC,CLNQ2022}.

Many biological searches, however, involve particles coupled to other molecules or constrained by tethers. Studies of harmonically coupled Brownian dimers demonstrate that their transport can depend sensitively on the coupling strength and the dynamics of the two constituents~\cite{Heinsalu2008Dimer}. The rate at which a harmonically coupled dimer crosses a potential barrier also depends on the coupling strength~\cite{Asfaw:2012:EDD}. Related work on tethered ligands shows how geometric and entropic constraints can change the time required to bind a surface receptor~\cite{BellTerentjev2017Tethered}. Similarly, in chemisorption, polymers attach to a surface through one or more reactive groups along the chain~\cite{Erban:2007:CPS}. For a protein bound to a chaperone, the position of the protein alone generally does not constitute a Markovian description: the internal separation and relaxation of the pair can influence target encounters. Such memory effects are known to influence the MFPTs of non-Markovian random walkers in confinement~\cite{Guerin:2016:MFP}. Consequently, an effective diffusion coefficient for the complex need not, by itself, determine its capture time. An additional question arises when the protein and chaperone interact differently with the target.

Target reactivity is another important ingredient. In imperfect narrow-escape problems, a particle may encounter a reactive boundary region without being captured immediately; the resulting mean reaction time depends on both diffusive search and surface reactivity~\cite{GuerinEtAl2023Imperfect,CengizLawley2024Imperfect}. Diffusion and surface kinetics also jointly determine the time scale of irreversible adsorption from a solution to a surface~\cite{Erban:2007:TSR}. Encounter-based formulations provide a complementary description in terms of repeated contacts with reactive surfaces~\cite{Grebenkov2023Encounter}. These results concern single-particle search or reaction mechanisms, whereas here the target-searching protein is mechanically coupled to a second particle that can itself bind to the target. This motivates investigating the joint effects of relative mobility, coupling strength, and chaperone--target affinity on the delivery time.

In the present work we investigate the MFPT of a protein to reach a target set while bound to a chaperone molecule (see Figure~\ref{fig:IntroChaperones}). We investigate this capture problem in one and two spatial dimensions. In the 1D scenario, we consider a domain $\Omega = [0,L]$ with the target set being the left endpoint, {\it i.e.}\ $B = \{0\}$. In the 2D scenario, we consider the narrow escape scenario with a bounded two-dimensional region $\Omega$ and a single boundary target $B = \partial\Omega_{\eps}$ of length $\eps$. In each case, we calculate the MFPT by analytical means where possible and numerical methods otherwise. The dependence of the MFPT on three main control parameters is investigated: the relative mobility of the protein to the chaperone ($\gamma$), the strength of the bond between the protein and chaperone ($\kappa$) and the affinity of the chaperone to the target ($K_a$).

The rest of the paper is organised as follows. In Section~\ref{sec2} we derive the governing equations of the dimer formed by the chaperone and the cargo protein and give detailed descriptions of the three control parameters $\gamma$, $\kappa$ and $K_a$. In Section~\ref{sec3}, we derive equations for the MFPT in the one-dimensional scenario when the chaperone has no affinity for the target ($K_a=0$). We observe numerically that dimerisation increases the global MFPT, and that for small chaperone molecules, $\gamma<\gamma^*\approx0.29$, the MFPT is maximised at an intermediate bond strength. In Section~\ref{sec31}, a multiple-scales analysis for strong bonds, $\kappa\gg1$, gives the limiting MFPT and the leading correction, whose coefficient changes sign at $\gamma^*$. In Section~\ref{sec4}, we consider a chaperone with high affinity for the target ($K_a=\infty$). When the chaperone is attached to the target, the MFPT is given in closed form and is always smaller than that of the free protein (Section~\ref{sec41}); when the chaperone is initially uniformly distributed, the MFPT has a minimum at an optimal bond strength, which is pronounced for $\gamma<1$ and disappears for $\gamma\gtrsim11.6$~(Section~\ref{sec42}). For finite affinity, we observe that the MFPT decreases monotonically as $K_a$ increases, so that a higher affinity of the chaperone for the target promotes faster capture of the protein. In Section~\ref{sec5}, we formulate the narrow escape problem for the dimer in two dimensions as an elliptic problem in four dimensions. We derive a three dimensional reduction of this problem and determine the strong-bond and weak-bond limits of the MFPT.  In Section~\ref{sec7}, we conclude with a discussion.

\section{Mathematical model of chaperone-assisted transport}

\label{sec2}

We consider the governing equations of two particles, a protein $P$ at position ${\mathbf r}_p \in \Omega \subset {\mathbb R}^d$ and a chaperone molecule $C$ at position ${\mathbf r}_c \in \Omega \subset {\mathbb R}^d$, where $d=1,2,3$ is the spatial dimension. The two molecules are connected by a harmonic spring with spring constant~$k$. The dynamics of this dimer system can be described by the Newton equations written in the form of two coupled Langevin equations~\cite{Rolls:2017:VRR}:
\bsub\label{lang}
\begin{eqnarray}
m_p \, \mbox{{\rm d}}\mathbf{v}_p
&=&
k \big( \mathbf{r}_c
- \mathbf{r}_{\!p}\big) \, \mbox{{\rm d}}t
\,-\,
\zeta_p \, \mathbf{v}_p \, \mbox{{\rm d}}t 
\,+\, 
\sqrt{2 k_{\mathrm{B}} T \zeta_p}
\; \mbox{{\rm d}}{\mathbf W}_p
\label{lang1}
\\[5pt]
m_c \, \mbox{{\rm d}}\mathbf{v}_c 
&=&
k \big( \mathbf{r}_{\!p} - \mathbf{r}_c \big) \, \mbox{{\rm d}}t
\,-\,
\zeta_c \, \mathbf{v}_c \, \mbox{{\rm d}}t 
\,+\, 
\sqrt{2 k_{\mathrm{B}} T \zeta_c}
\; \mbox{{\rm d}}{\mathbf W}_c
\label{lang2}
\end{eqnarray}
\esub
\vskip -5.5mm
where $\mbox{{\rm d}}\mathbf{r}_{\!p} = \mathbf{v}_p \, \mbox{{\rm d}}t$ and $\mbox{{\rm d}}\mathbf{r}_c = \mathbf{v}_c \, \mbox{{\rm d}}t$, and the three terms on the right-hand side describe the spring force, friction and random force, respectively; $m_p$, $\mathbf{v}_p$ and $\zeta_p$ (resp.~$m_c$, $\mathbf{v}_c$ and $\zeta_c$) are the mass, velocity and frictional drag coefficient of protein $P$ (resp.~chaperone $C$), $T$ is absolute temperature, $k_{\mathrm{B}}$ is Boltzmann's constant, and $\mbox{{\rm d}}{\mathbf W}_p$ and $\mbox{{\rm d}}{\mathbf W}_c$ are $d$-dimensional vectors of independent Wiener processes. Coarse-grained stochastic models can be derived from, or parametrised by, more detailed molecular dynamics models~\cite{Erban:2014:MDB,Erban:2016:CAM,Erban:2020:CMD}, and both levels of description are used to simulate biopolymers such as nucleic acids~\cite{Erban:2023:APB}. We will study equations~(\ref{lang}) in the overdamped Brownian dynamics limit taking the form
\bsub\label{BD}
\begin{eqnarray}
\zeta_p \, \mbox{{\rm d}}\mathbf{r}_{\!p} 
&=&
k \big( \mathbf{r}_c
- \mathbf{r}_{\!p}\big) \, \mbox{{\rm d}}t
\,+\, 
\sqrt{2 k_{\mathrm{B}} T \zeta_p}
\; \mbox{{\rm d}}{\mathbf W}_p
\label{BD1} \\[5pt]
\zeta_c \, \mbox{{\rm d}}\mathbf{r}_c 
&=&
k \big( \mathbf{r}_{\!p} - \mathbf{r}_c \big) \, \mbox{{\rm d}}t
\,+\, 
\sqrt{2 k_{\mathrm{B}} T \zeta_c}
\; \mbox{{\rm d}}{\mathbf W}_c
\label{BD2}
\end{eqnarray}
\esub
\vskip -5.5mm
and describe particles $P$ and $C$ as balls with radii $\sigma_p$ and $\sigma_c$, respectively. Then their frictional drag coefficients can be calculated by Stokes' law, giving
$$
\zeta_p \,=\, 6 \pi \,\mu \,\sigma_p
\qquad\mbox{and}\qquad 
\zeta_c \,=\, 6 \pi \,\mu \,\sigma_c
$$ 
where $\mu$ is the solvent viscosity. Using the Einstein--Smoluchowski relations, we obtain diffusion constants $D_{\!p}$ and $D_c$ of molecules
$P$ and $C$, respectively, in the form
\begin{equation}
D_{\!p} 
\,=\, 
\frac{k_{\mathrm{B}} T}{\zeta_p}
\,=\,
\frac{k_{\mathrm{B}} T}{6 \pi \,\mu \,\sigma_p}
\qquad
\mbox{and}
\qquad D_c 
\,=\, \frac{k_{\mathrm{B}} T}{\zeta_c}
\,=\,
\frac{k_{\mathrm{B}} T}{6 \pi \,\mu \,\sigma_c}\,.
\label{einsmo}
\end{equation}
Then equations~(\ref{BD}) can be rewritten as
\bsub\label{BDwithD}
\begin{eqnarray}
\mbox{{\rm d}}\mathbf{r}_{\!p} 
&=&
\kappa \, D_{\!p} \, \big( \mathbf{r}_c
- \mathbf{r}_{\!p}\big) \, \mbox{{\rm d}}t
+ 
\sqrt{2 D_{\!p}}
\; \mbox{{\rm d}}{\mathbf W}_p
\label{BDwithDa}
\\    
\mbox{{\rm d}}\mathbf{r}_c
&=&
\kappa \, D_c \, \big( \mathbf{r}_{\!p}- \mathbf{r}_c \big) \, \mbox{{\rm d}}t
+ 
\sqrt{2 D_c}
\; \mbox{{\rm d}}{\mathbf W}_c
\label{BDwithDb}
\end{eqnarray}
\esub
\vskip -5.5mm
where 
\begin{equation}
\kappa
\,=\,
\frac{k}{k_{\mathrm{B}} T}
\label{defkappa}
\end{equation}
is a (scaled) spring constant which quantifies the strength of the bond. Since $\kappa$ has units of inverse length squared, the conditions $\kappa\gg1$ and $\kappa\ll1$ are understood with lengths measured in units of the size of the domain $\Omega$; for $\Omega=[0,L]$, they mean $\kappa L^2\gg1$ and $\kappa L^2\ll1$, respectively. For $\kappa\gg1$, the two particles are strongly coupled and remain close together. In the scenario where $0\leq \kappa \ll1$, the particles are weakly coupled, or not at all in the case $\kappa=0$. If $\kappa=0$, then equations~(\ref{BDwithD}) simplify to
\begin{equation}
\label{BDwithDakis0}
\mbox{{\rm d}}\mathbf{r}_{\!p} 
\, =\,
\sqrt{2 D_{\!p}}
\; \mbox{{\rm d}}{\mathbf W}_p 
\qquad
\mbox{and}
\qquad
\mbox{{\rm d}}\mathbf{r}_c 
\, =\,
\sqrt{2 D_c}
\; \mbox{{\rm d}}{\mathbf W}_c
\end{equation}
which gives the standard Brownian motion for $P$ (without any modulation by the chaperone molecule~$C$). We will use the case $\kappa=0$ to compare it with the chaperone-assisted transport problems. The value of~$\kappa$ is one of the parameters which we will vary. Another one is the size of the chaperone molecule, or more precisely, its relative size as compared to the protein $P$, defined by
\begin{equation}
\gamma
\,=\,
\frac{\sigma_c}{\sigma_p}
\,=\,
\frac{D_{\!p}}{D_c}\,.
\label{gammadef}
\end{equation}
To study the capture rate of particle $P$ with respect to the main control parameters $\kappa$ and $\gamma$, we also need to specify the interaction of the chaperone molecule with the boundary of the domain (including the target). We will consider that this is done by a reversible reaction with the binding site~\cite{Lipkova:2011:ABD,Erban:2009:SMR}
\begin{equation}
{\mbox{ \raise 0.4 mm \hbox{$C+B$}}}
\;
\mathop{\stackrel{\displaystyle\longrightarrow}\longleftarrow}^{k_b}_{k_u}
\;
{\mbox{\raise 0.4 mm\hbox{$\overline{CB}$}}}\,,
\label{reversiblereaction}
\end{equation}
where $B$ is the binding site on the boundary of the domain, $\overline{CB}$ denotes the bound state, and $k_b$ (resp.~$k_u$) are reaction rate constants of the binding (resp.~unbinding) chemical reactions. The corresponding equilibrium constant 
\begin{equation}
K_a =  \frac{k_b}{k_u}
\label{affKa}
\end{equation}
describes the affinity of the chaperone molecule $C$ towards the target site $B$. If $K_a=0,$ then the chaperone molecule does not interact with the target site and we generically apply a reflecting boundary condition for $C$ on the whole boundary $\partial \Omega$ in this scenario. This special case is studied in Section~\ref{sec3}, where we consider the problem of capture in an interval and in particular we investigate the impact of the chaperone molecule on the capture, by varying parameters $\kappa$ and $\gamma$, given by equations~(\ref{defkappa}) and~(\ref{gammadef}), respectively. In Section~\ref{sec4}, we consider the limiting case of (infinitely) high affinity, {\it i.e.}\ $K_a = \infty$ in equation~(\ref{affKa}). 

\subsection{Equivalent description of the dimer system}

\label{sec21}

Our model has been formulated in terms of equations~(\ref{BDwithD}) governing the time evolution of positions ${\mathbf r}_p \in \Omega$ and ${\mathbf r}_c \in \Omega$. If we consider equations~(\ref{BDwithD}) in $\Omega={\mathbb R}^d$, then they can be equivalently rewritten using the new coordinates
\begin{equation}\label{eqn:xi_eta}
{\boldsymbol{\xi}} = \frac{\mathbf{r}_{\!p} + \gamma \,\mathbf{r}_c}{1+\gamma}
\qquad  
\mbox{and}
\qquad
{\boldsymbol{\eta}}= \mathbf{r}_c-\mathbf{r}_{\!p},
\end{equation}
where $\boldsymbol{\xi}$ is the average of the two positions weighted by the friction coefficients $\zeta_p$ and $\zeta_c$ ({\it i.e.}\ by the radii $\sigma_p$ and $\sigma_c$, rather than by the masses), which we call the centre-of-mass coordinate for simplicity, and $\boldsymbol{\eta}$ is the separation variable. The inverse transform is given by
\begin{equation}
\label{eq:SingleParticle}
\mathbf{r}_{\!p} = \boldsymbol{\xi} - \frac{\gamma \boldsymbol{\eta}}{1+\gamma}
\qquad 
\mbox{and}
\qquad
\mathbf{r}_c = \boldsymbol{\xi}  + \frac{\boldsymbol{\eta}}{1+\gamma}.
\end{equation}
The resulting equations for quantities \eqref{eqn:xi_eta} are
\bsub\label{eqxiboth}
\begin{align}
\mbox{{\rm d}} \boldsymbol{\xi} &= \sqrt{\frac{2 D_{\!p}}{1+\gamma} }\,\mbox{{\rm d}}{\mathbf W}_{\!\xi}
\label{eqxi} 
\\[4pt] \mbox{{\rm d}}\boldsymbol{\eta} &= - \kappa D_c (1+\gamma) \,  {\boldsymbol{\eta}}\, \mbox{{\rm d}}t + \sqrt{2 D_c (1+\gamma)} \,\mbox{{\rm d}}{\mathbf W}_{\!\eta}
\label{eqeta}
\end{align}
\esub
\vskip -5.5mm
where subscripts in ${\mathbf W}_{\!\xi}$ and ${\mathbf W}_{\!\eta}$ highlight that the noise terms are not correlated. In particular, the centre-of-mass coordinate $\boldsymbol{\xi}$ satisfies isotropic diffusion while the separation coordinate $\boldsymbol{\eta}$ follows the mean-reverting Ornstein--Uhlenbeck process. The probability density of the separation coordinate being $\boldsymbol{\eta}=(\eta_1,\ldots,\eta_d)\in\mathbb{R}^d$ at time $t$ given that it was $\boldsymbol{\eta}_0=(\eta_{0,1},\ldots , \eta_{0,d})\in\mathbb{R}^d$ at time $t_0$ is given \cite{gardiner2009stochastic} by
\begin{eqnarray*}
&& \hspace{-3mm}\varrho\big( \boldsymbol{\eta},t \big| \boldsymbol{\eta}_0, t_0 \big)
=
\left(
\frac{\kappa}{2 \pi \left( 1 - \exp\left[ - 2 \kappa D_c (1+\gamma) (t-t_0) \right] \right)}
\right)^{\!d/2}
\quad
\\
&&\hspace{-3mm}\times \exp\left[ - \frac{\kappa}{ 
2 \left( 1 - \exp\left[ - 2 \kappa D_c (1+\gamma) (t-t_0) \right] \right)} 
\sum_{i=1}^d \left(\eta_i
-
\eta_{0,i} \exp\left[ - \kappa D_c (1+\gamma) (t-t_0) \right]\right)^{2}
\right],
\end{eqnarray*}
for spatial dimensions $d=1,2,3$. The stationary (equilibrium) distribution $\varrho_s\big( \boldsymbol{\eta}\big) = \lim_{t\to\infty} \varrho\big( \boldsymbol{\eta},t\big)$ is given as
\begin{equation}\label{eq:stationary_gap}
\varrho_s\big( \boldsymbol{\eta}\big)
=
\left(
\frac{\kappa}{2 \pi}
\right)^{\!d/2}
\exp\!\left[ - \frac{\kappa}{2} 
\sum_{i=1}^d \eta_i^2
\right]=
\left(
\frac{\kappa}{2 \pi }
\right)^{\!d/2}
\exp\left[ -\frac{\kappa}{2} 
|\boldsymbol{\eta}|^2
\right].
\end{equation}
In particular, the stationary distribution of the separation coordinate $\boldsymbol{\eta}$ is independent of the diffusion constants $D_{\!p}$ and $D_c$. In the case where $\kappa\gg1$, we see from equations~(\ref{eqeta}) and~(\ref{eq:stationary_gap}) that the two particles remain very close. If we formally pass to the limit $\kappa\to\infty$, and assume that $\br_c \approx \br_{\!p} \approx \boldsymbol{\xi}$, we find that $\boldsymbol{\xi}$ obeys the Brownian dynamics~(\ref{eqxi}),
where the diffusivity of the combined particle satisfies 
\[
\frac{D_{\!p}}{1+\gamma}
= 
\frac{D_c D_{\!p}}{D_c+D_{\!p}}=
\underbrace{\Big( \frac{D_{\!p}}{D_c+ D_{\!p}} \Big) }_{<1} D_c = \underbrace{\Big( \frac{D_c}{D_c+ D_{\!p}} \Big)}_{<1} D_{\!p},
\]
so that the dimer mobility is always less than that of the protein or the chaperone in isolation, {\it i.e.}\ larger particles, which form when two smaller ones bind, have lower mobilities on account of their larger size and drag~(\ref{einsmo}). Our problem fully simplifies to the single-particle case by choosing the spring constant to be~$\kappa=0.$ Then we recover the standard FPT theory for protein $P$ following the standard Brownian motion~(\ref{BDwithDakis0}). This case is discussed in Section~\ref{sec22}.

\subsection{One-dimensional results in the absence of a chaperone}

\label{sec22}

In Sections~\ref{sec3} and~\ref{sec4}, we will study one-dimensional problems where the domain of interest is the interval $\Omega=[0,L]$, for $L>0.$ If $\kappa=0$, then equation~(\ref{BDwithDakis0}) is written for the one-dimensional variable $r_{\!p} \in \Omega$ as
\begin{equation}
\mbox{{\rm d}} r_{\!p} 
\,=\,
\sqrt{2 D_{\!p}}
\; \mbox{{\rm d}}W_p\,.
\label{BDwithDakis01D}
\end{equation}
The target site is placed at the left boundary of the interval~$[0,L]$, {\it i.e.} at $r_{\!p}=0$. In particular, equation~(\ref{BDwithDakis01D}) is solved with the absorbing boundary at $r_{\!p}=0$ and a reflecting boundary at $r_{\!p}=L$. We denote by $f(r_{\!p})$ the average time to reach the target site given that the protein started at position $r_{\!p}$ at time $t=0$. The escape time $f(r_{\!p})$ satisfies the ordinary differential equation~\cite{Erban:2020:SMR}
\begin{equation}
\label{mfpt1Dbase}
\frac{\mbox{d}^2 f}{\mbox{d} r_{\!p}^2} 
\,=\, 
- \frac{1}{D_{\!p}}, \qquad 0 < r_{\!p}< L,
\end{equation}
with boundary conditions
\begin{equation}
f(0)=0
\qquad
\mbox{and}
\qquad
\frac{\mbox{d} f}{\mbox{d} r_{\!p}} 
(L)
=
0.
\label{mfpt2bc}
\end{equation}
Solving the boundary value problem~(\ref{mfpt1Dbase})--(\ref{mfpt2bc}), we obtain
$$
f(r_{\!p}) \,=\, \frac{r_{\!p}\,(2L-r_{\!p})}{2 D_{\!p}}.
$$
In Sections~\ref{sec3} and~\ref{sec4}, we will study the dependence of the {\it global} MFPT, see equation~(\ref{globalMFPT}). The {\it global} MFPT is, in general, a function of all our parameters of interest: $\kappa$, $\gamma$ and $K_a$. To simplify our notation, we will denote the {\it global} MFPT as $\tau(\kappa)$, highlighting in our plots its dependence on the spring constant~$\kappa$, while keeping other parameters fixed. Considering $\kappa=0$, we can calculate the global MFPT by
\begin{equation}
\tau(0) \,=\, \frac{1}{|\Omega|} 
\int_{\Omega} f(r_{\!p}) \, \mbox{{\rm d}} r_{\!p} 
\,=\, \frac{1}{L}\int_{r_{\!p}=0}^L
\frac{r_{\!p}\,(2L-r_{\!p})}{2 D_{\!p}}
\, \mbox{{\rm d}} r_{\!p} \,=\,
\frac{L^2}{3 D_{\!p}}\,,
\label{globalMFPTkis0}
\end{equation}
where $|\Omega|$ denotes the length of the interval $\Omega$ (and the area of $\Omega$ in Section~\ref{sec5}). We note that the same baseline value, $\tau(0)$, is obtained for any combination of values of parameters $\gamma$ and $K_a$, because the size and affinity of the chaperone molecule are irrelevant for the case $\kappa=0.$

\section{MFPT analysis for the chaperone molecule with no affinity towards the target site}

\label{sec3}

\begin{figure}[t]
    \centering
\setlength{\subfigcapskip}{1pt}\setlength{\subfigtopskip}{0pt}
\subfigure[$D_c\geq D_{\!p}$\ $(\gamma\leq1)$.]{\includegraphics[width=0.32\linewidth]{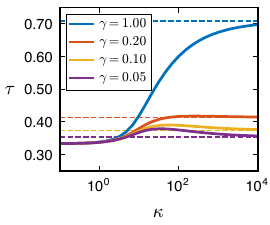}}
\hfill
\subfigure[$D_c\leq D_{\!p}$\ $(\gamma\geq1)$.]{\includegraphics[width=0.32\linewidth]{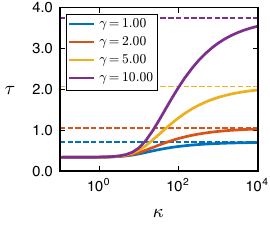}}
\hfill
\subfigure[$\kappa_{\textrm{max}}$ vs $\gamma =D_{\!p}/D_c$.]{\includegraphics[width=0.32\linewidth]{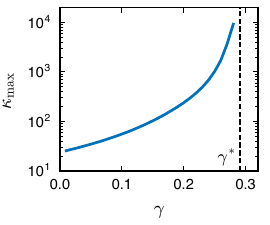}}
\caption{The global MFPT $\tau$ versus $\kappa$ for a range of diffusivity ratios $\gamma = D_{\!p}/D_c$, computed from~$(\ref{eqnMFPT})$ for $L=1$ and $D_{\!p}=1$; the dashed horizontal lines are the large-$\kappa$ limits $\tau_\infty$ given by~$(\ref{eq:tauinf})$. \hfill\break {\rm (a)} Case $D_c\geq D_{\!p}$, where dimerisation can generate a local maximum in the mean capture time. \hfill\break {\rm (b)} Case $D_c\leq D_{\!p}$, where $\tau$ increases monotonically with $\kappa$ and dimerisation always inhibits capture. \hfill\break {\rm (c)} The value $\kappa_{\textrm{max}}$ of $\kappa$ which maximises the mean first passage time $\tau$, which exists for $\gamma<\gamma^*\approx0.29$; the dashed vertical line marks $\gamma^*$, the zero of $c_1(\gamma)$ in~$(\ref{eq:taucorrection})$.\label{fig:MFPTvsK}}
\end{figure}

\begin{figure}[t]
    \centering
\setlength{\subfigcapskip}{1pt}\setlength{\subfigtopskip}{0pt}
\makebox[\linewidth][l]{\includegraphics[scale=0.9]{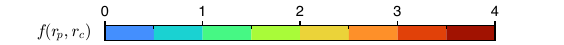}}\\[1pt]
\subfigure[$f(r_{\!p},r_c)$ for $\kappa=10^2$.]{\includegraphics[scale=0.9]{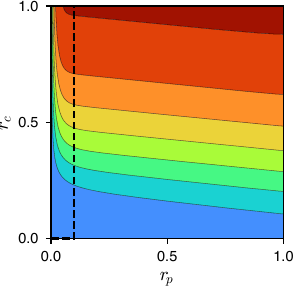}}
\hfill
\subfigure[Enlargement of $0\le r_{\!p}\le 0.1$.]{\includegraphics[scale=0.9]{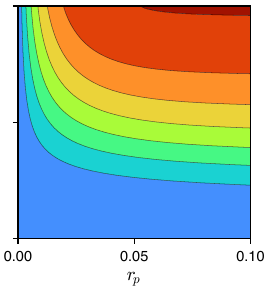}}
\hfill
\subfigure[$f(r_{\!p},\frac12)$ vs $r_{\!p}$.]{\includegraphics[scale=0.9]{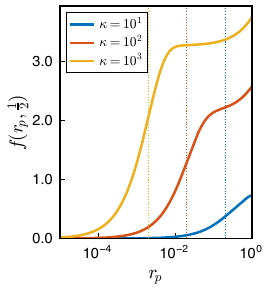}}
\caption{Solutions $f(r_{\!p},r_c)$ of~$(\ref{eqnMFPT})$ for $\gamma=10$, $L=1$ and $D_{\!p}=1$. \hfill\break {\rm (a)} We visualise the solution for $\kappa=10^2$ as filled contours of $f$ with spacing $0.5$; the dashed box marks the region $0\le r_{\!p}\le 0.1$ shown in detail in panel~{\rm (b)}. \hfill\break {\rm (b)} The boundary layer along the absorbing boundary $r_{\!p}=0$ (note the stretched $r_{\!p}$ axis). \hfill\break {\rm (c)} Cross-sections $f(r_{\!p},\frac12)$ for $\kappa=10^1$, $10^2$ and $10^3$ on a logarithmic $r_{\!p}$ axis; the dotted vertical lines mark $r_{\!p}=1/(\kappa r_c)$, the predicted width of the layer.\label{fig:layer}}
\end{figure}

Our goal is to investigate how the chaperone molecule can enhance or inhibit the search for the target site depending on the values of the parameters $\kappa$, $\gamma$ and $K_a$. Here, we consider the case $K_a=0$ in equation~(\ref{affKa}), {\it i.e.}\ the chaperone molecule sees all boundary conditions as reflective. In the particular case of dimer transport in the one-dimensional interval~$[0,L]$, we can gain additional insights into the capture rate at particular absorbing sites. The equations \eqref{BDwithD} for $(r_{\!p},r_c)\in \Omega\times\Omega = [0,L]^2$ are now
\begin{equation*}
\mbox{d} \begin{pmatrix}
    r_{\!p}\\r_c
\end{pmatrix} 
\,=\, \kappa 
\begin{pmatrix} -D_{\!p} & \phantom{-}D_{\!p}\\ \phantom{-}D_c & -D_c\end{pmatrix}\begin{pmatrix}
    r_{\!p}\\r_c
\end{pmatrix} \mbox{d}t 
\,+\, \begin{pmatrix}
\sqrt{2D_{\!p}} & 0\\ 0 & \sqrt{2D_c} 
\end{pmatrix}
\begin{pmatrix}
\mbox{d}W_p
\\
\mbox{d}W_c
\end{pmatrix}.
\end{equation*}
The forward Kolmogorov equation (Fokker--Planck) associated with this system $\varrho(r_{\!p},r_c,t)$ is given by
\begin{align*}
\frac{\partial \varrho}{\partial t} &
= D_{\!p} \frac{\partial^2 \varrho}{\partial r_{\!p}^2} 
+ 
D_c \frac{\partial^2 \varrho}{\partial r_c^2} 
- 
\kappa D_{\!p}
\frac{\partial }{\partial r_{\!p}} \Big( (r_c-r_{\!p})
\, \varrho \Big) +  \kappa D_c\frac{\partial }{\partial r_c} \Big( (r_c-r_{\!p}) \, \varrho \Big)\\
&= \frac{\partial }{\partial r_{\!p}}\underbrace{\left( D_{\!p}\frac{\partial \varrho}{\partial r_{\!p}} - \kappa D_{\!p}(r_c-r_{\!p}) \, \varrho \right)}_{\mathcal{J}_p} +  \frac{\partial }{\partial r_c}\underbrace{\left( D_c\frac{\partial \varrho}{\partial r_c} + \kappa D_c (r_c-r_{\!p}) \, \varrho \right)}_{\mathcal{J}_c}= \mathcal{Q} \,\varrho,
\end{align*}
where $-\mathcal{J}_p$ and $-\mathcal{J}_c$ are the components of the probability flux, and the operator $\mathcal{Q}$ and its adjoint $\mathcal{Q}^{\ast}$ are given by
\begin{align*}
\mathcal{Q} &\,=\, 
D_{\!p}\frac{\partial }{\partial r_{\!p}}\left( \frac{\partial }{\partial r_{\!p}} - \kappa(r_c-r_{\!p}) \right) + D_c \frac{\partial }{\partial r_c}\left( \frac{\partial }{\partial r_c} + \kappa(r_c-r_{\!p}) \right),
\\
\mathcal{Q}^{\ast} &\,=\, D_{\!p} \frac{\partial^2 }{\partial r_{\!p}^2} + D_c \frac{\partial^2 }{\partial r_c^2} + \kappa (r_c-r_{\!p}) \Big( D_{\!p} \frac{\partial}{\partial r_{\!p}} - D_c \frac{\partial}{\partial r_c}\Big).
\end{align*}
The mean first passage time $f(r_{\!p},r_c)$ for absorption of a particle initially at $(r_{\!p},r_c)$ then satisfies $\mathcal{Q}^{\ast} f = -1$, specifically the equation
\begin{equation}
\label{mfpt}
D_{\!p} \frac{\partial^2 f}{\partial r_{\!p}^2} 
+ 
D_c \frac{\partial^2 f}{\partial r_c^2} 
+ 
\kappa (r_c-r_{\!p})\left( D_{\!p}\frac{\partial f}{\partial r_{\!p}} - D_c \frac{\partial f}{\partial r_c} \right) \;=\; -1.
\end{equation}
This equation can be equivalently represented as
\bsub\label{eqnMFPT}
\begin{equation}\label{eqnMFPT_p}
D_{\!p} \frac{\partial }{\partial r_{\!p}}\left( \frac{\partial f}{\partial r_{\!p}} + \kappa (r_c-r_{\!p}) \, f \right) + D_c\frac{\partial }{\partial r_c}\left( \frac{\partial f}{\partial r_c} - \kappa (r_c-r_{\!p})\,f \right) + \kappa(D_{\!p}+ D_c) f \;=\; -1.
\end{equation}
To augment this equation, we consider the scenario where the chaperone molecule with position $r_c$ is reflected at both $r_c=0$ and $r_c=L$, while the protein with position $r_{\!p}$ is absorbed at $r_{\!p}=0$ and reflected at $r_{\!p}=L$. This gives the conditions
\begin{align}
\frac{\partial f}{\partial r_{\!p}} &= 0, \qquad r_{\!p} = L , 
\label{eqMFPTbc1}
\qquad r_c \in[0,L];\\
\frac{\partial f}{\partial r_c} &= 0, \qquad r_{\!p} \in [0,L], \qquad r_c = 0,L;
\label{eqMFPTbc2}\\
f &= 0, \qquad r_{\!p} = 0, \qquad r_c \in[0,L].
\label{eqMFPTbc3}
\end{align}
\esub
\vskip -5.5mm
To gain insight into the capture process, we solve the partial differential equation (PDE) system~\eqref{eqnMFPT} numerically using the hierarchical Poincar\'e--Steklov (HPS) spectral method, implemented in the software package {\tt jaxhps}~\cite{Melia:2025:JAX,Melia:2025:HAH}, in the domain
\begin{equation*}
\Omega \times \Omega \,=\, [0,L]^2.
\end{equation*} A useful quantity to compute for comparison purposes is the \emph{global} MFPT,
\begin{equation}
\tau(\kappa) \,=\, \frac{1}{|\Omega|^2} 
\int_{\Omega \times \Omega} f(\br) \, \mbox{{\rm d}} \br 
\,=\, \frac{1}{L^2}\int_{r_{\!p}=0}^L
\int_{r_c=0}^L
f(r_{\!p},r_c) \,\mbox{{\rm d}} r_c \, \mbox{{\rm d}} r_{\!p} \,,
\label{globalMFPT}
\end{equation}
which gives an overall measure of trapping by averaging over all initial locations $\br = (r_{\!p},r_c)\in \Omega\times\Omega = [0,L]^2$. In our illustrative numerical simulations, we choose
\begin{equation}\label{parsec2}
D_{\!p} = 1,
\qquad
K_a = 0,
\qquad
L = 1.
\end{equation}
Then the global MFPT for the chaperone-free case $\kappa=0$ is given by~(\ref{globalMFPTkis0}) as $\tau(0)=1/3$. In Figure~\ref{fig:MFPTvsK}, we present the dependence of the global MFPT~(\ref{globalMFPT}) on the value of the constant $\kappa$ for different choices of the parameter $\gamma$, given by~(\ref{gammadef}).  In Figure~\ref{fig:MFPTvsK}(a), we present results for $\gamma<1$, {\it i.e.} for the case where the size of the chaperone molecule $C$ is smaller than the size of the protein $P$. We observe that $\tau$ (as a function of $\kappa$) has a global maximum for sufficiently small chaperone size, while it increases monotonically for $\gamma=1$. On the other hand, the global MFPT $\tau$ is a strictly increasing function of $\kappa$ for $\gamma>1$ as observed in Figure~\ref{fig:MFPTvsK}(b). The argument of the maximum, $\kappa_{\max}$, is plotted as a function of the chaperone size $\gamma$ in Figure~\ref{fig:MFPTvsK}(c). It increases rapidly with $\gamma$ and tends to infinity as $\gamma \to \gamma^* \approx 0.29$, so that the maximum exists only for $\gamma < \gamma^*$; this threshold is explained by the asymptotic analysis in Section~\ref{sec31}. 
We observe that, in the case of zero affinity $K_a=0$, the {\it global} MFPT $\tau(\kappa)$ given by~(\ref{globalMFPT}) satisfies
\begin{equation}
\tau(\kappa) \ge \tau(0),
\qquad
\mbox{for all values} \; \kappa>0 \; \mbox{and} \;  \gamma>0\,.
\label{taukzeroaff}
\end{equation}
This observation is supported by a regular perturbation expansion of~(\ref{eqnMFPT}) for small $\kappa$, which gives $\tau(\kappa) = L^2/(3D_{\!p}) + \kappa L^4/(240 D_{\!p}) + {\mathcal O}(\kappa^2)$, so that $\tau(\kappa)>\tau(0)$ for sufficiently small $\kappa>0$, and the leading correction does not depend on $\gamma$. Typical solutions of~(\ref{eqnMFPT}) are shown in Figure~\ref{fig:layer} for $\gamma=10$. As $\kappa$ increases, the level sets of $f$ align with the lines on which the centre of mass $(r_{\!p}+\gamma r_c)/(1+\gamma)$ of the dimer is constant, see~(\ref{eqn:xi_eta}), except in a thin layer along the absorbing boundary $r_{\!p}=0$, where $f$ drops sharply to zero (Figure~\ref{fig:layer}(a)--(b)). In this layer, diffusion of the protein balances the drift $\kappa\,(r_c-r_{\!p})\,D_{\!p}\,\partial f/\partial r_{\!p}$ in~(\ref{mfpt}), which pulls the protein away from the target towards the chaperone molecule, so the layer has width ${\mathcal O}\big((\kappa r_c)^{-1}\big)$, as confirmed by the cross-sections in Figure~\ref{fig:layer}(c). A protein starting in this layer is likely to reach the target before the bond pulls it back; otherwise, the dimer first relaxes to the slow manifold $r_{\!p}\approx r_c$ studied in Section~\ref{sec31}. Resolving this layer for large $\kappa$ requires a fine discretisation near $r_{\!p}=0$.

\FloatBarrier
\subsection{Asymptotic behaviour for strong binding $\kappa\gg1$}

\label{sec31}

In Figure~\ref{fig:MFPTvsK}, the global MFPT $\tau(\kappa)$ approaches a plateau as $\kappa\to\infty$ for every value of $\gamma$. In this section, we derive the value of this plateau directly from the boundary value problem~(\ref{eqnMFPT}) and identify the order of the leading correction. Following~(\ref{eqn:xi_eta}), we introduce the one-dimensional centre of mass and separation coordinates
\begin{equation}
\xi \,=\, a\, r_{\!p} + b\, r_c,
\qquad
\eta \,=\, r_c - r_{\!p},
\qquad
\mbox{where}
\qquad
a \,=\, \frac{1}{1+\gamma},
\qquad
b \,=\, \frac{\gamma}{1+\gamma},
\label{eq:xieta1D}
\end{equation}
so that $a+b=1$ and $\partial_{r_{\!p}} = a\,\partial_\xi - \partial_\eta$, $\partial_{r_c} = b\,\partial_\xi + \partial_\eta$. Since $\gamma D_c = D_{\!p}$, the mixed derivatives cancel, $-a D_{\!p} + b D_c = 0$, and the drift in the $\xi$ direction vanishes, $a D_{\!p} - b D_c = 0$. Consequently, equation~(\ref{mfpt}), or equivalently~(\ref{eqnMFPT_p}), becomes
\begin{equation}
\begin{split}
\bar{D}\, \frac{\partial^2 f}{\partial \xi^2}
\,+\,
D_s \left( \frac{\partial^2 f}{\partial \eta^2} - \kappa\, \eta\, \frac{\partial f}{\partial \eta}\right)
\,=\, -1, \\
\bar{D} \,=\, \frac{D_{\!p}}{1+\gamma} \,=\, \frac{D_{\!p} D_c}{D_{\!p}+D_c},
\qquad
D_s \,=\, D_{\!p} + D_c,
\end{split}
\label{eq:MFPTxieta}
\end{equation}
which is the backward equation of the decoupled processes~(\ref{eqxiboth}). The square $[0,L]^2$ is mapped onto the parallelogram ${\mathcal P} = \{ (\xi,\eta) \, : \, 0 \le \xi - b\eta \le L, \ 0 \le \xi + a \eta \le L \}$ and, since the Jacobian of the transformation~(\ref{eq:xieta1D}) is $a+b=1$, the global MFPT~(\ref{globalMFPT}) is
$$
\tau(\kappa) \,=\, \frac{1}{L^2} \iint_{\mathcal P} f \, \mbox{d}\xi\, \mbox{d}\eta.
$$
The boundary conditions~(\ref{eqMFPTbc1})--(\ref{eqMFPTbc3}) become
\bsub\label{eq:bcxieta}
\begin{align}
a\, \frac{\partial f}{\partial \xi} - \frac{\partial f}{\partial \eta} &= 0, \quad \xi = L + b\eta, \ \, -L\le \eta \le 0;
\label{eq:bcxieta1}\\
b\, \frac{\partial f}{\partial \xi} + \frac{\partial f}{\partial \eta} &= 0, \quad \xi = -a\eta, \ \, -L\le \eta \le 0, \ \mbox{ and } \ \xi = L - a\eta, \ \, 0\le \eta \le L;
\label{eq:bcxieta2}\\
f &= 0, \quad \xi = b\eta, \ \, 0\le \eta \le L.
\label{eq:bcxieta3}
\end{align}
\esub
\vskip -5.5mm
The oblique derivatives in~(\ref{eq:bcxieta1})--(\ref{eq:bcxieta2}) are the conormal derivatives associated with the operator in~(\ref{eq:MFPTxieta}), {\it i.e.}\ the reflecting boundaries remain zero-flux boundaries in the new coordinates.

For $\kappa\gg1$, the separation $\eta$ relaxes on the fast time scale $(\kappa D_s)^{-1}$ to its stationary distribution~(\ref{eq:stationary_gap}) of width $\kappa^{-1/2}$, while $\xi$ evolves on the ${\mathcal O}(1)$ time scale $L^2/\bar{D}$. We therefore introduce the scaled separation $y = \kappa^{1/2} \eta$ and seek an asymptotic solution of \eqref{eq:MFPTxieta} in terms of a multiple-scale expansion
\begin{equation}
f(\xi,\eta) \,=\, f_0(\xi,y) \,+\, \kappa^{-1/2} f_1(\xi,y) \,+\, \kappa^{-1} f_2(\xi,y) \,+\, \dots,
\qquad
y \,=\, \kappa^{1/2}\eta.
\label{eq:fexpansion}
\end{equation}
In terms of $(\xi,y)$, equation~(\ref{eq:MFPTxieta}) becomes
$$
\bar{D}\, \frac{\partial^2 f}{\partial \xi^2} + \kappa D_s\, {\mathcal L} f \,=\, -1,
\qquad
{\mathcal L} \,=\, \frac{\partial^2}{\partial y^2} - y \frac{\partial}{\partial y}.
$$
At ${\mathcal O}(\kappa)$ and ${\mathcal O}(\kappa^{1/2})$, we have ${\mathcal L} f_0(\xi,y) = {\mathcal L} f_1(\xi,y) = 0$. The general solution of ${\mathcal L} G(\xi,y) = 0$ is
\begin{equation}
G(\xi,y) \,=\, A_1(\xi) \,+\, A_2(\xi) \int_0^y \exp\!\left(\frac{s^2}{2}\right) \mbox{d}s,
\label{eq:Lgsol}
\end{equation}
and the zero-flux conditions~(\ref{eq:bcxieta1})--(\ref{eq:bcxieta2}) on the part of the boundary with $\eta<0$, where $y\to-\infty$ with $|y| = {\mathcal O}(\kappa^{1/2})$, force $A_2=0$. Hence $f_0(\xi,y) = F_0(\xi)$ is independent of the separation, and similarly $f_1(\xi,y) = F_1(\xi)$. At ${\mathcal O}(1)$, we have
$$
\bar{D}\, F_0''(\xi) + D_s\, {\mathcal L} f_2(\xi,y) \,=\, -1.
$$
Multiplying by $\exp(-y^2/2)$, which spans the null space of the adjoint of ${\mathcal L}$, and integrating over $y$ gives a solvability condition for $F_0$ that yields the following full problem
\bsub\label{eq:F0problem}
\begin{align}
\bar{D}\, F_0''(\xi) &= -1, \qquad 0 < \xi < L;
\label{eq:F0problem_a}\\[4pt]
F_0(0) &= 0, \qquad F_0'(L) = 0.
\label{eq:F0problem_b}
\end{align}
\esub
\vskip -5.5mm
Since $\eta = {\mathcal O}(\kappa^{-1/2})$, both molecules lie within ${\mathcal O}(\kappa^{-1/2})$ of the centre of mass, so that $F_0$ inherits the boundary conditions of a single particle at $\xi$, namely absorption at $\xi=0$, where the protein reaches the target, and reflection at $\xi=L$. Solving~(\ref{eq:F0problem}), we conclude that
\begin{equation}
f(r_{\!p}, r_c) \,\sim\, F_0(\xi) \,=\, \frac{\xi\,(2L-\xi)}{2 \bar{D}},
\qquad
\xi \,=\, \frac{r_{\!p} + \gamma\, r_c}{1+\gamma},
\qquad
\mbox{as} \quad \kappa\to\infty.
\label{eq:Flargekappa}
\end{equation}
In particular, for strong binding, the MFPT depends on the initial positions of $P$ and $C$ only through their centre of mass, even when the two molecules are initially far apart. The dimer then behaves as a single particle with diffusivity $\bar{D}$ started from the initial centre of mass, cf.~equation~(\ref{eqxi}).

To evaluate the global MFPT~(\ref{globalMFPT}), we note that if $r_{\!p}$ and $r_c$ are independent and uniformly distributed in $[0,L]$, then $\xi$ given by~(\ref{eq:xieta1D}) has mean $L/2$ and variance $(a^2+b^2)L^2/12$. Integrating~(\ref{eq:Flargekappa}), and using $1 - a^2 - b^2 = 2ab$, we obtain
\begin{equation}
\begin{split}
\tau_\infty \,=\, \lim_{\kappa\to\infty} \tau(\kappa)
\,=\, \frac{L^2}{3\bar{D}} \left( 1 + \frac{ab}{4} \right)
\,=\, \frac{L^2\,(4\gamma^2 + 9\gamma + 4)}{12\, D_{\!p}\, (1+\gamma)},
\\
\frac{\tau_\infty}{\tau(0)} \,=\, 1 + \gamma + \frac{\gamma}{4(1+\gamma)}.
\end{split}
\label{eq:tauinf}
\end{equation}
The factor $1+\gamma$ in~(\ref{eq:tauinf}) is the reduction of the mobility of the dimer, see~(\ref{eqxi}). The additional term $\gamma/(4(1+\gamma))$ arises because the initial centre of mass is not uniformly distributed in $[0,L]$, but is more concentrated around its mean $L/2$. Since $F_0$ is concave, this increases the global MFPT. Thus $\tau_\infty$ exceeds the value $L^2/(3\bar{D})$ of a single particle with diffusivity $\bar{D}$ started from a uniform distribution, the largest relative difference being $1/16$ at $\gamma=1$. We also note that $\tau_\infty \ge \tau(0)$ for all $\gamma>0$, in agreement with~(\ref{taukzeroaff}), with equality only in the limit $\gamma\to0$.

\begin{figure}[tbp]
\centering
\setlength{\subfigcapskip}{1pt}\setlength{\subfigtopskip}{0pt}
\subfigure[$\kappa^{1/2}(\tau-\tau_\infty)$ vs $\kappa$.]{\includegraphics[width=0.48\linewidth]{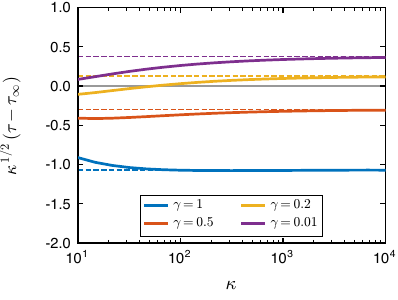}}
\hfill
\subfigure[$c_1$ vs $\gamma =D_{\!p}/D_c$.]{\includegraphics[width=0.48\linewidth]{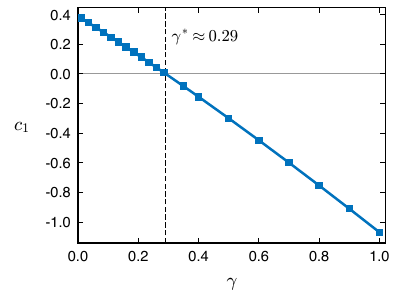}}
\caption{Numerical validation of the expansion~$(\ref{eq:taucorrection})$ for $L=1$ and $D_{\!p}=1$. \hfill\break {\rm (a)} The scaled difference $\kappa^{1/2}(\tau(\kappa)-\tau_\infty)$, with $\tau_\infty$ given by~$(\ref{eq:tauinf})$, for $\gamma = 1$, $0.5$, $0.2$ and $0.01$. The dashed lines are the extrapolated values of $c_1(\gamma)$. \hfill\break {\rm (b)} The coefficient $c_1(\gamma)$, obtained by fitting $\tau(\kappa) - \tau_\infty = c_1 \kappa^{-1/2} + c_2 \kappa^{-1}$ for $10^3 \le \kappa \le 8\times10^3$. The coefficient changes sign at $\gamma^* \approx 0.29$ (dashed line). \label{fig:c1}}
\end{figure}

The approximation~(\ref{eq:Flargekappa}) is not uniformly valid in ${\mathcal P}$. Boundary layers of width ${\mathcal O}(\kappa^{-1/2})$ form at the corners $(0,0)$ and $(L,L)$ of the square. We hence propose that the corrected behaviour as $\kappa\to\infty$ is of the form
\begin{equation}
\tau(\kappa) \,=\, \tau_\infty \,+\, c_1(\gamma)\, \kappa^{-1/2} \,+\, {o}\big(\kappa^{-1/2}\big),
\qquad
\kappa\to\infty,
\label{eq:taucorrection}
\end{equation}
where the coefficient $c_1(\gamma)$ is determined by solving associated corner problems. We therefore expect the global MFPT to approach its limit~(\ref{eq:tauinf}) as described by~(\ref{eq:taucorrection}) with the sign of $c_1$ determining whether $\tau(\kappa)$ approaches its limit from above or from below. If $c_1(\gamma) > 0$, then $\tau(\kappa)$ must decrease towards $\tau_\infty$ for large $\kappa$ and therefore attains a global maximum at a finite value $\kappa_{\max}$, which is consistent with the behaviour observed for small chaperones in Figure~\ref{fig:MFPTvsK}(a) and~(c). As a numerical validation of~(\ref{eq:taucorrection}), we compute
$$
c_1(\gamma) \,=\, \lim_{\kappa\to\infty} \kappa^{1/2}\big(\tau(\kappa) - \tau_\infty\big)
$$
from numerical solutions of~(\ref{eqnMFPT}) obtained with the HPS method~\cite{Melia:2025:JAX}, with $\tau_\infty$ given by~(\ref{eq:tauinf}), and plot it as a function of $\gamma$ in Figure~\ref{fig:c1}. Figure~\ref{fig:c1}(a) shows that $\kappa^{1/2}(\tau(\kappa)-\tau_\infty)$ approaches a constant for large $\kappa$, confirming that the leading correction to~(\ref{eq:tauinf}) is of order $\kappa^{-1/2}$. Figure~\ref{fig:c1}(b) shows that $c_1(\gamma)$ decreases with $\gamma$ and changes sign at $\gamma^* \approx 0.29$. Consequently, $\tau(\kappa)$ attains a maximum at a finite $\kappa_{\max}$ for $\gamma < \gamma^*$ and approaches $\tau_\infty$ from below for $\gamma > \gamma^*$, consistent with the monotonic increase observed numerically in Figure~\ref{fig:MFPTvsK}. As $\gamma \to \gamma^*$, the maximum moves to infinity, $\kappa_{\max} \to \infty$, which is the vertical asymptote in Figure~\ref{fig:MFPTvsK}(c).

\section{The case of high affinity of the chaperone molecule towards the target}

\label{sec4}
In this section, we investigate the limiting case of (infinitely) high affinity, {\it i.e.}\ $K_a = \infty$ in equation~(\ref{affKa}). Then the chaperone molecule binds to the target as soon as it finds it and the dimer is attached to the target by the chaperone molecule while the protein $P$ searches for the target.

\subsection{Dimer in one dimension attached to the target by the chaperone molecule}\label{sec41}

\begin{figure}[tbp]
\centering
\setlength{\subfigcapskip}{1pt}\setlength{\subfigtopskip}{0pt}
\subfigure[$\tau^0(\kappa)/\tau(0)$ vs $\kappa$.]{\includegraphics[width=0.48\linewidth]{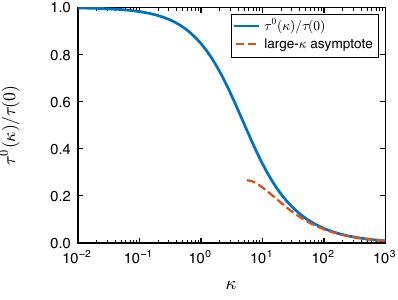}}
\hfill
\subfigure[$f^0(r_{\!p})$ vs $r_{\!p}$.]{\includegraphics[width=0.48\linewidth]{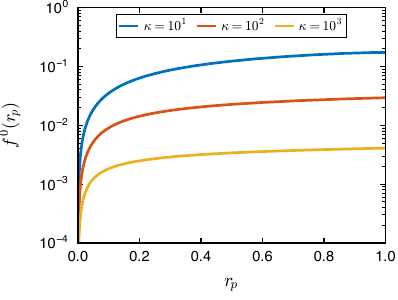}}
\caption{The chaperone molecule attached to the target, for $L=1$. \hfill\break {\rm (a)} The acceleration factor $\tau^0(\kappa)/\tau(0)$ given by~$(\ref{globalMFPThighaff})$ as a function of $\kappa = k/(k_{\mathrm{B}}T)$; the ratio is independent of $D_{\!p}$ and $D_c$. The dashed curve is the large-$\kappa$ asymptote~$(\ref{tau0largekappa})$. \hfill\break {\rm (b)} The MFPT $f^0(r_{\!p})$ given by~$(\ref{frphighaff})$ for $D_{\!p}=1$ and $\kappa = 10^1$, $10^2$ and $10^3$, on a logarithmic vertical axis. For every starting position $r_{\!p}$, the MFPT decreases as $\kappa$ increases. \label{fig:1dattached}}
\end{figure}

In this case we consider that the chaperone molecule is initially bound to the target $r_c=0$. After setting $r_c=0$ in equation \eqref{mfpt}, we note that the equation for the mean first passage time $f^0(r_{\!p})$ (where the superscript $0$ indicates that $r_c=0$, rather than $\kappa=0$) for absorption of a protein $P$ initially at position $r_{\!p}$ reduces to
\begin{equation}
\label{mfpt2}
\frac{\mbox{d}^2 f^0}{\mbox{d} r_{\!p}^2} 
\,-\,
r_{\!p} \kappa 
\frac{\mbox{d} f^0}{\mbox{d} r_{\!p}} 
\,=\, 
- \frac{1}{D_{\!p}}, \qquad 0 < r_{\!p}< L,
\end{equation}
with boundary conditions~(\ref{mfpt2bc}).
Multiplying equation~(\ref{mfpt2}) by $\exp\big[-r_{\!p}^2 \kappa/2\big]$, we get
$$
\frac{\mbox{d}}{\mbox{d} r_{\!p}}
\left(
\exp\!\left[-\frac{r_{\!p}^2\kappa}{2}\right]
\frac{\mbox{d} f^0}{\mbox{d} r_{\!p}} 
\right)
\,=\, 
- \frac{1}{D_{\!p}}
\, \exp\!\left[-\frac{r_{\!p}^2 \kappa}{2}\right].
$$
Integrating over the interval $[r_{\!p},L]$ and using boundary conditions~(\ref{mfpt2bc}), we get
$$
\frac{\mbox{d} f^0}{\mbox{d} r_{\!p}} (r_{\!p})
\,=\, 
\frac{\sqrt{\pi}}{D_{\!p} \sqrt{2\kappa}}
\, 
\left(
\mbox{erf}\!\left[\sqrt{\frac{\kappa}{2}} \,L\right]
-
\mbox{erf}\!\left[\sqrt{\frac{\kappa}{2}} \,r_{\!p}\right]
\right)
\,\exp\!\left[\frac{r_{\!p}^2 \kappa}{2}\right].
$$
Integrating over the interval $[0,r_{\!p}]$ and using boundary conditions~(\ref{mfpt2bc}), we get
\begin{equation}
f^0(r_{\!p})
\,=\, 
\frac{\sqrt{\pi }}{D_{\!p} \sqrt{2\kappa}}
\, 
\int_0^{r_{\!p}}
\left(
\mbox{erf}\!\left[\sqrt{\frac{\kappa}{2}} \,L\right]
-
\mbox{erf}\!\left[\sqrt{\frac{\kappa}{2}} \,y\right]
\right)
\,\exp\!\left[\frac{y^2 \kappa}{2}\right]
\,
\mbox{d} y.
\label{frphighaff}
\end{equation}
The global MFPT is given by (compare with equations~(\ref{globalMFPTkis0}) and~(\ref{globalMFPT}))
\begin{eqnarray}
\tau^0(\kappa) \,&=&\, \frac{1}{|\Omega|} 
\int_{\Omega} f^0(r_{\!p}) \, \mbox{{\rm d}} r_{\!p} 
\nonumber
\\
\,&=&\, \frac{\sqrt{\pi }}{D_{\!p} L\sqrt{2\kappa}}
\, 
\int_{0}^L \!
\int_0^{r_{\!p}}
\left(
\mbox{erf}\!\left[\sqrt{\frac{\kappa}{2}} \,L\right]
-
\mbox{erf}\!\left[\sqrt{\frac{\kappa}{2}} \,y\right]
\right)
\,\exp\!\left[\frac{y^2 \kappa}{2}\right]
\,
\mbox{d} y
\, \mbox{{\rm d}} r_{\!p} 
\nonumber 
\\
\,&=&\, \frac{\sqrt{\pi}}{D_{\!p} L\sqrt{2\kappa}}
\, 
\int_{0}^L \!
(L-r_{\!p})
\left(
\mbox{erf}\!\left[\sqrt{\frac{\kappa}{2}} \,L\right]
-
\mbox{erf}\!\left[\sqrt{\frac{\kappa}{2}} \,r_{\!p}\right]
\right)
\,\exp\!\left[\frac{r_{\!p}^2 \kappa}{2}\right]
\, \mbox{{\rm d}} r_{\!p} \,.
\label{globalMFPThighaff}
\end{eqnarray}
As a check on the validity of this expression, we consider the limit $\kappa \to 0$ where the protein is only weakly attracted to the target. We calculate that 
$$
\lim_{\kappa \to 0}
\tau^0(\kappa)
\,=\,
\frac{L^2}{3 D_{\!p}}\,,
$$
{\it i.e.} $\tau^0(\kappa)$ converges to the result given by equation~(\ref{globalMFPTkis0}). There are several observations about this expression that are worthy of comment. First, the acceleration factor $\tau^0(\kappa)/\tau(0)$ is independent of both diffusion constants $D_{\!p}$ and $D_c$, as seen by dividing~(\ref{globalMFPThighaff}) by $\tau(0) = L^2/(3D_{\!p})$, and depends on $\kappa$ and $L$ only through the dimensionless combination $\kappa L^2$. Second, as illustrated in Figure~\ref{fig:1dattached}, the global MFPT given by~(\ref{globalMFPThighaff}) satisfies
\begin{equation}
\tau^0(\kappa) < \tau(0),
\quad
\mbox{for all values} \quad \kappa>0.
\label{taukinfoaff}
\end{equation}
To show~(\ref{taukinfoaff}), we write the derivative of~(\ref{frphighaff}) as
$$
\frac{\mbox{d} f^0}{\mbox{d} r_{\!p}} (r_{\!p})
\,=\,
\frac{1}{D_{\!p}} \int_{r_{\!p}}^L
\exp\!\left[\frac{\kappa\,(r_{\!p}^2 - s^2)}{2}\right] \mbox{d}s
\,<\,
\frac{L - r_{\!p}}{D_{\!p}},
\qquad 0 \le r_{\!p} < L,
$$
since the integrand is less than one for $s > r_{\!p}$. Integrating from $0$ to $r_{\!p}$, we find that $f^0(r_{\!p})$ is smaller than the MFPT $r_{\!p}(2L-r_{\!p})/(2D_{\!p})$ of the free protein for every $r_{\!p} \in (0,L]$, and~(\ref{taukinfoaff}) follows by averaging over $\Omega$. Physically, the spring pulls the protein towards the target, which can only accelerate its capture. Moreover, the integrand is a decreasing function of $\kappa$, so $f^0(r_{\!p})$ decreases monotonically with $\kappa$ for every starting position $r_{\!p}\in(0,L]$, as shown in Figure~\ref{fig:1dattached}(b).

In particular, $\tau^0(\kappa) \to 0$ as $\kappa \to \infty$, but only slowly. For $\kappa \gg 1$, the integrand in~(\ref{frphighaff}), multiplied by the prefactor $\sqrt{\pi/(2\kappa)}$, behaves as $(\kappa y)^{-1}$ outside a layer of width ${\mathcal O}(\kappa^{-1/2})$ at the target, so that $f^0(r_{\!p})$ grows logarithmically with $r_{\!p}$. Evaluating~(\ref{globalMFPThighaff}) asymptotically, we obtain
\begin{equation}
\tau^0(\kappa)
\,=\,
\frac{\log\!\big(2 \kappa L^2\big) + \gamma_E - 2}{2 D_{\!p}\, \kappa}
\,+\, {\mathcal O}\big(\kappa^{-3/2}\big),
\qquad \kappa L^2 \to \infty,
\label{tau0largekappa}
\end{equation}
where $\gamma_E \approx 0.5772$ is the Euler--Mascheroni constant. Thus, once the chaperone molecule is attached to the target, the capture of the protein is faster by the factor ${\mathcal O}(\kappa L^2/\log(\kappa L^2))$.

\subsection{The chaperone molecule uniformly distributed}\label{sec42}

We still consider $K_a=\infty$, so that a chaperone molecule which reaches the target at $r_c=0$ remains bound there, but we now let the protein and the chaperone molecule start at independent, uniformly distributed positions in $[0,L]$, as in Section~\ref{sec3}, rather than with the chaperone molecule at the target as in Section~\ref{sec41}. This allows a direct comparison of the global MFPT $\tau(\kappa)$ with the case $K_a=0$ studied in Section~\ref{sec3}. The MFPT $f(r_{\!p},r_c)$ satisfies equation~(\ref{mfpt}) with the boundary conditions
\bsub
\label{largeKbc}
\begin{align}
\frac{\partial f}{\partial r_{\!p}} &= 0, \qquad r_{\!p} = L , 
\qquad r_c \in[0,L];\label{largeKbc1}\\
\frac{\partial f}{\partial r_c} &= 0, \qquad r_{\!p} \in [0,L], \qquad r_c = L;\label{largeKbc2}\\
f &= 0, \qquad r_{\!p} = 0, \qquad r_c \in[0,L];\label{largeKbc3}\\
f &=f^0(r_{\!p}), \qquad r_c=0, \qquad r_{\!p} \in[0,L].\label{largeKbc4}
\end{align}
\esub
\vskip -5.5mm
The boundary conditions~(\ref{largeKbc}) differ from the boundary conditions~(\ref{eqMFPTbc1})--(\ref{eqMFPTbc3}) of problem~(\ref{eqnMFPT}) studied in Section~\ref{sec3} (for $K_a=0$) by changing the boundary condition~(\ref{eqMFPTbc2}) at $r_c=0$ from zero-flux to $f=f^0(r_{\!p})$ in equation~(\ref{largeKbc4}). Here $f^0(r_{\!p})$, given by~\eqref{frphighaff}, is the MFPT of Section~\ref{sec41} for a chaperone molecule that starts at the target. The condition~(\ref{largeKbc4}) follows from the strong Markov property: if the chaperone molecule reaches the target first, with the protein at $r_{\!p}$, then the remaining time to capture is, on average, $f^0(r_{\!p})$. The global MFPT $\tau(\kappa)$ is again given by~(\ref{globalMFPT}). We solve~(\ref{mfpt}) with boundary conditions~(\ref{largeKbc}) using the HPS method, as in Section~\ref{sec3}.

\begin{figure}[tbp]
    \centering
\setlength{\subfigcapskip}{1pt}\setlength{\subfigtopskip}{0pt}
\includegraphics[scale=0.9]{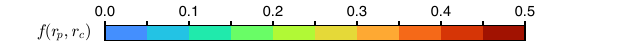}\\[1pt]
\subfigure[$\kappa=10^1$.]{\includegraphics[scale=0.9]{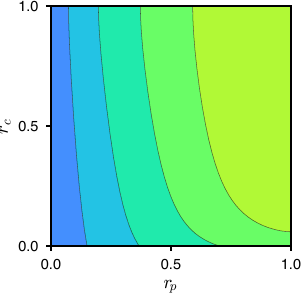}}
\hfill
\subfigure[$\kappa=10^2$.]{\includegraphics[scale=0.9]{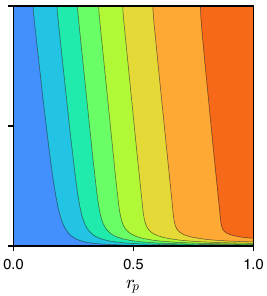}}
\hfill
\subfigure[$\kappa=10^3$.]{\includegraphics[scale=0.9]{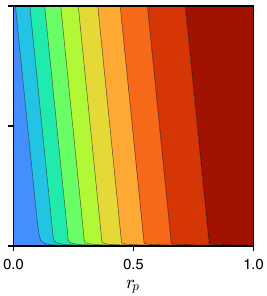}}
\caption{Solutions $f(r_{\!p},r_c)$ of~$(\ref{mfpt})$ with boundary conditions~$(\ref{largeKbc})$, when the chaperone molecule binds irreversibly to the target $(K_a=\infty)$, for $\gamma=0.1$, $L=1$ and $D_{\!p}=1$, shown as filled contours with spacing $0.05$ on a common colour scale. On $r_c=0$, $f$ equals the solution $f^0(r_{\!p})$ of~$(\ref{frphighaff})$. \label{fig:Kainfsol}}
\end{figure}

Typical solutions of~(\ref{mfpt}) with boundary conditions~(\ref{largeKbc}) are shown in Figure~\ref{fig:Kainfsol} for $\gamma=0.1$, {\it i.e.} for a chaperone molecule that diffuses ten times faster than the protein, so that it often reaches the target first. Away from $r_c=0$, the level sets of $f$ again align with the lines of constant centre of mass as $\kappa$ increases, while for large $\kappa$ a thin layer forms along $r_c=0$, across which $f$ decreases to the boundary values $f^0(r_{\!p})$. Binding of the chaperone molecule reduces the global MFPT: for $\kappa=10^1$, $10^2$ and $10^3$ we obtain $\tau = 0.152$, $0.217$ and $0.314$, compared with $\tau = 0.373$, $0.390$ and $0.381$ for $K_a=0$.

\begin{figure}[tbp]
\centering
\setlength{\subfigcapskip}{1pt}\setlength{\subfigtopskip}{0pt}
\subfigure[$\gamma<1$.]{\includegraphics[width=0.325\linewidth]{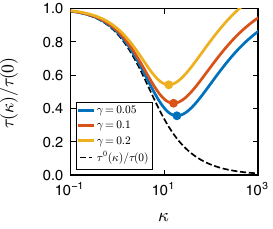}}
\hfill
\subfigure[$\gamma\geq1$.]{\includegraphics[width=0.325\linewidth]{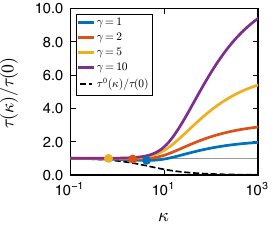}}
\hfill
\subfigure[$\kappa_{\min}$ vs $\gamma$.]{\includegraphics[width=0.325\linewidth]{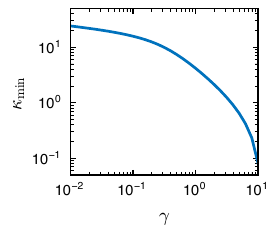}}
\caption{The global MFPT $\tau(\kappa)/\tau(0)$ for the case where the chaperone molecule binds irreversibly to the target $(K_a=\infty)$, computed by solving~$(\ref{mfpt})$ with boundary conditions~$(\ref{largeKbc})$ for $L=1$ and $D_{\!p}=1$, where $\tau(0)=L^2/(3D_{\!p})$. The dashed curve is $\tau^0(\kappa)/\tau(0)$, given by~$(\ref{globalMFPThighaff})$, the global MFPT when the chaperone molecule is permanently bound at the target (Section~$\ref{sec41}$), and the grey line in panel~{\rm (b)} marks $\tau=\tau(0)$. Solid dots mark the minimum of each curve; for $\gamma=10$ it lies at $\kappa\approx0.08$, outside the range shown. \hfill\break {\rm (a)} For $\gamma<1$, $\tau$ has a pronounced minimum at an intermediate $\kappa$ value. \hfill\break {\rm (b)} For the values $\gamma\geq1$ shown, the minimum is shallow, and $\tau$ exceeds $\tau(0)$ for sufficiently large $\kappa$. \hfill\break {\rm (c)} The value $\kappa_{\min}$ of $\kappa$ that minimises $\tau$, as a function of $\gamma$. \label{fig:Kainf}}
\end{figure}

The dependence of the global MFPT on $\kappa$ is shown in Figure~\ref{fig:Kainf}. For weak coupling, $\kappa\to0$, the two molecules move independently and $\tau(\kappa)\to\tau(0)=L^2/(3D_{\!p})$ for all $\gamma$. For a chaperone molecule that diffuses faster than the protein ($\gamma<1$), Figure~\ref{fig:Kainf}(a), we observe that the global MFPT has a minimum at an intermediate binding strength. In this regime the chaperone molecule frequently reaches the target before the protein, after which the protein is drawn towards the target by the harmonic potential, and $\tau(\kappa)$ follows the lower bound $\tau^0(\kappa)$ for $\kappa\lesssim 1$. As $\kappa$ increases further, the dimer increasingly moves as a single particle, the chaperone molecule no longer reaches the target independently of the protein, and $\tau(\kappa)$ increases again. For a chaperone molecule that diffuses more slowly than the protein ($\gamma\ge1$), we observe in Figure~\ref{fig:Kainf}(b) that the reduction of $\tau$ is small at moderate $\kappa$ values. The minimiser $\kappa_{\min}$ decreases monotonically as $\gamma$ increases (Figure~\ref{fig:Kainf}(c)), from $\kappa_{\min}\approx24.2$ for $\gamma=0.01$ to $\kappa_{\min}\approx4.2$ for $\gamma=1$ and $\kappa_{\min}\approx0.08$ for $\gamma=10$. For $\gamma\gtrsim11.6$, we observe numerically that $\tau(\kappa)$ increases monotonically with $\kappa$, so that there is no optimal bond strength.

Comparing with Section~\ref{sec3}, we find that for every $\gamma$ and $\kappa$ considered, the global MFPT for $K_a=\infty$ is smaller than that for $K_a=0$, so binding of the chaperone molecule to the target accelerates capture in all cases considered. The benefit is largest for small $\gamma$ and moderate $\kappa$: at $\kappa=10$ the ratio of the two global MFPTs is $0.36$ for $\gamma=0.05$ and $0.76$ for $\gamma=1$. As $\kappa\to\infty$ the ratio tends to one (at $\kappa=10^4$ it is $0.93$ for $\gamma=0.05$ and $0.99$ for $\gamma=1$), since a tightly bound dimer reaches $r_c=0$ and $r_{\!p}=0$ at almost the same time. Consequently, the growth of $\tau(\kappa)$ for $\gamma\ge1$ in Figure~\ref{fig:Kainf}(b) is inherited from the slower diffusion of the dimer, as described by~(\ref{eq:tauinf}) for $K_a=0$, and not caused by binding to the target.

\subsection{Finite binding affinity with target}

In the previous sections, we considered the MFPT in the limiting cases of no binding ($K_a =0$) and irreversible binding ($K_a = \infty$) of the chaperone to the target. We now investigate the scenario of finite affinity of the chaperone for the target where $0<K_a<\infty$. In one dimension, the binding reaction in~(\ref{reversiblereaction}) is described by a reactive (Robin) boundary condition~\cite{Erban:2007:RBC,Chapman:2016:RBC} at $r_c=0$, in which $k_b$ has units of length per unit time and $k_u$ has units of inverse time, so that $K_a$ has units of length. We introduce two MFPTs: $f(r_{\!p},r_c)$, the MFPT of the protein when the chaperone molecule is free and the initial positions are $(r_{\!p},r_c)$, and $g(r_{\!p})$, the MFPT of the protein when the chaperone molecule is bound to the target and the protein is at $r_{\!p}$. While the chaperone is bound, the protein diffuses in the harmonic potential centred at the target, and the chaperone unbinds with rate $k_u$, after which it is free at $r_c=0$. Consequently, $f$ satisfies equation~(\ref{mfpt}) in $[0,L]^2$ with the boundary conditions
\bsub
\label{finiteKabc}
\begin{align}
\frac{\partial f}{\partial r_{\!p}} &= 0, \qquad r_{\!p} = L , 
\qquad r_c \in[0,L];\label{finiteKabc1}\\
\frac{\partial f}{\partial r_c} &= 0, \qquad r_{\!p} \in [0,L], \qquad r_c = L;\label{finiteKabc2}\\
f &= 0, \qquad r_{\!p} = 0, \qquad r_c \in[0,L];\label{finiteKabc3}\\
D_c \frac{\partial f}{\partial r_c} &= k_b \big( f - g(r_{\!p}) \big), \qquad r_c=0, \qquad r_{\!p} \in[0,L],\label{finiteKabc4}
\end{align}
\esub
\vskip -5.5mm
while $g$ satisfies
\begin{equation}
\begin{split}
D_{\!p} \left( \frac{\mbox{d}^2 g}{\mbox{d} r_{\!p}^2}
\,-\,
\kappa\, r_{\!p} 
\frac{\mbox{d} g}{\mbox{d} r_{\!p}} \right)
\,+\,
k_u \big( f(r_{\!p},0) - g(r_{\!p}) \big)
\,=\, 
- 1, \qquad 0 < r_{\!p}< L, \\
g(0) = 0, \quad \frac{\mbox{d} g}{\mbox{d} r_{\!p}}(L) = 0.
\end{split}
\label{finiteKag}
\end{equation}
The coupled problem~(\ref{mfpt}), (\ref{finiteKabc}) and~(\ref{finiteKag}) contains both limiting cases studied above. If $k_b=0$, then the boundary condition~(\ref{finiteKabc4}) reduces to the zero-flux condition and $f$ is the solution of problem~(\ref{eqnMFPT}) studied in Section~\ref{sec3}. If $k_u=0$, then equation~(\ref{finiteKag}) reduces to~(\ref{mfpt2}) with boundary conditions~(\ref{mfpt2bc}), so that $g = f^0$, and if also $k_b\to\infty$, then the boundary condition~(\ref{finiteKabc4}) becomes~(\ref{largeKbc4}). In general, the MFPT depends on $k_b$ and $k_u$ separately and not only on their ratio $K_a = k_b/k_u$. This is in contrast to the escape of a single particle from a domain with a sticky boundary, where the mean escape time depends on the adsorption and desorption rates only through their ratio~\cite{Scher:2023:ESP}. However, using~(\ref{finiteKabc4}), the unbinding term in~(\ref{finiteKag}) can be written as $k_u \big( f(r_{\!p},0) - g(r_{\!p}) \big) = (D_c/K_a) \, \partial f/\partial r_c (r_{\!p},0)$. In the limit $k_b\to\infty$, the boundary condition~(\ref{finiteKabc4}) reduces to $f(r_{\!p},0)=g(r_{\!p})$ and the MFPT depends on the reaction rate constants only through $K_a$. In particular, the limit $k_b \to \infty$ with $k_u$ fixed is equivalent to the irreversible binding of Section~\ref{sec42}, because a chaperone molecule which unbinds at the target rebinds immediately. On the other hand, if $k_u \to 0$ with $k_b$ fixed, then $g=f^0$, but the chaperone molecule can still be reflected from the target before it binds, and the condition~(\ref{largeKbc4}) is not recovered. The case $K_a = \infty$ of Section~\ref{sec4} therefore has to be understood as $k_b \to \infty$ and $K_a \to \infty$, while the case $K_a=0$ of Section~\ref{sec3} is recovered for $K_a\to 0$, either as $k_b \to 0$ or as $k_u\to\infty$.

\begin{figure}[tbp]
\centering
\setlength{\subfigcapskip}{1pt}\setlength{\subfigtopskip}{0pt}
\subfigure[$\kappa = 0.1$]{\includegraphics[width=0.48\linewidth]{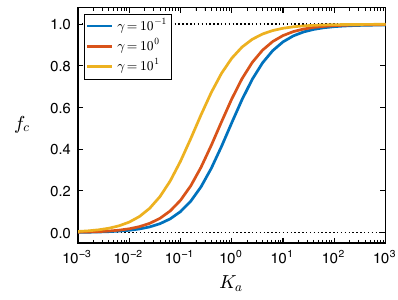}}
\hfill
\subfigure[$\gamma = 1$]{\includegraphics[width=0.48\linewidth]{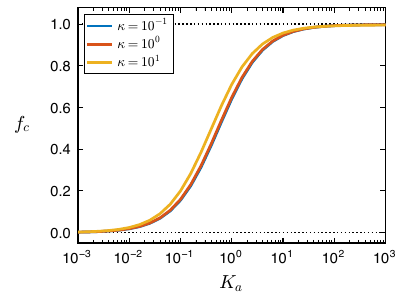}}
\caption{The scaled MFPT $f_c$ at the initial location $(r_{\!p},r_c)=(L/2,0)$ as a function of the affinity $K_a = k_b/k_u$, computed from the coupled problem~$(\ref{mfpt})$, $(\ref{finiteKabc})$ and~$(\ref{finiteKag})$ for $L=1$, $D_{\!p}=1$ and $k_b=10^3$. The dotted lines mark the limits $f_c=0$ $(K_a=0)$ and $f_c=1$ $(K_a=\infty)$. We use: \hfill\break {\rm (a)} $\kappa=0.1$ and $\gamma = 0.1$, $1$ and $10$. \hfill\break {\rm (b)} $\gamma=1$ and $\kappa = 0.1$, $1$ and $10$.  \label{fig:finite_Ka}}
\end{figure}

To compare the MFPT across values of the parameters $\gamma$ and $\kappa$, we consider the scaled quantity
\begin{equation}
    f_c = \frac{ f - f_{K_a=0} }{f_{K_a=\infty} - f_{K_a=0}},
\end{equation}
where $f$ is the solution of the coupled problem~(\ref{mfpt}), (\ref{finiteKabc}) and~(\ref{finiteKag}), $f_{K_a=0}$ is the solution of~(\ref{eqnMFPT}) and $f_{K_a=\infty}$ is the solution of~(\ref{mfpt}) with boundary conditions~(\ref{largeKbc}). We evaluate $f_c$ at the initial location $(r_{\!p},r_c)=(L/2,0)$, where the chaperone molecule starts at the target, so that $f_{K_a=\infty}(L/2,0) = f^0(L/2)$. Figure~\ref{fig:finite_Ka} shows $f_c$ computed with the HPS method for $L=1$ and $D_{\!p}=1$. We fix $k_b = 10^3$ and vary the affinity through $k_u = k_b/K_a$, so that $K_a\to\infty$ corresponds to $k_u\to0$. In all cases, $f_c$ increases monotonically with $K_a$ from $0$ to a limiting value which differs from $1$ by less than $0.5\%$, the difference being due to the finite value of $k_b$. The MFPT therefore decreases monotonically from its value for $K_a=0$ to approximately its value for $K_a=\infty$. Not surprisingly, higher affinity of the chaperone for the target increases the capture rate.

\section{Narrow escape of a dimer}\label{sec5}

The narrow escape problem is a fundamental problem which seeks the time for a cargo to be delivered to a small site~\cite{Schuss2014,Singer:2006:NEP2,Ward:2010:NEP,Caginalp:2012:EP,GREBENKOV2016,Lindsay2015}. In this section, we consider narrow escape theory in two dimensions for the dimer inside a domain $\Omega\subset\mathbb{R}^2$ with a smooth boundary $\partial\Omega$. We assume that there is an absorbing portion of the boundary $\partial\Omega_{a}$ (denoted $\partial\Omega_{\eps}$ in Figs.~\ref{fig:IntroChaperones} and~\ref{fig:MFPT_dimer}) and a reflecting portion of the boundary $\partial\Omega_r$ such that $\partial\Omega = \partial\Omega_{a} \cup \partial\Omega_r$. In the following, we assume that the boundary window is centred at a point on the boundary and is an arc of length $\eps$.

\subsection{The mean first passage time problem for the dimer}\label{sec:NEP_MFPT}

We begin by recalling that the stochastic differential equations (SDEs) governing the displacement of the centre of mass $\boldsymbol{\xi}$ and separation were given in \eqref{eqxiboth} to be
\begin{equation}\label{eqxiNEP}
\mbox{{\rm d}} \boldsymbol{\xi} = \sqrt{2\bar{D}}\,\mbox{{\rm d}}{\mathbf W}_{\!\xi},
\qquad
\mbox{{\rm d}} \bolde = - \kappa D_s \,  \bolde \, \mbox{{\rm d}}t + \sqrt{2 D_s} \,\mbox{{\rm d}}{\mathbf W}_{\!\eta},
\end{equation}
where ${\mathbf W}_{\!\xi}$ and ${\mathbf W}_{\!\eta}$ are independent Brownian motions and, as in Section~\ref{sec31},
\[
    \bar{D} = \frac{D_{\!p}}{1+\gamma} = \frac{D_{\!p} D_c}{D_{\!p}+D_c}, \qquad D_s = D_{\!p} + D_c = D_c (1+\gamma).
\]
To derive a differential equation for the MFPT, we apply a similar process to that carried out in Section~\ref{sec3}. We identify the adjoint operator of the process to be
\begin{equation}
\mathcal{Q}^{\ast} := \bar{D} \, \Delta_{\boldsymbol{\xi}} + D_s ( \Delta_{\boldsymbol{\eta}} - \kappa \boldsymbol{\eta} \cdot \nabla_{\boldsymbol{\eta}}).
\end{equation}
The mean first passage time $f(\boldsymbol{\xi},\bolde)$ satisfies the PDE $\mathcal{Q}^{\ast} f= -1$. To establish boundary conditions on $f$, we adopt several assumptions. 

\begin{itemize}
    \item[A1.] Boundary interactions occur through the centre of mass variable $\bxi$, without consideration of the positions of the individual protein and chaperone molecules.
    \item[A2.] When the dimer centre hits a reflecting portion of the boundary ($\bxi\in\partial\Omega_r$), it is reflected back into the domain.
     \item[A3.] When the dimer centre hits the absorbing portion of the boundary, it is reflected if $|\bolde| \geq \eps$ and absorbed if $|\bolde| < \eps$. For simplicity, we use the same length $\eps$ for the size of the window and for the separation below which the dimer can be absorbed.
\end{itemize}

We define the state space for the process to be $\Omega\times\mathbb{R}^2$, with boundary
$\partial\Omega\times\mathbb{R}^2$. We partition this boundary into the absorbing
part and the reflecting part,
\begin{equation}
\Sigma_a=\partial\Omega_a\times\big\{\bolde\in\mathbb{R}^2:|\bolde|<\eps\big\},
  \qquad
\Sigma_r=\big(\partial\Omega\times\mathbb{R}^2\big)\setminus\Sigma_a,
  \label{eq:gate-Sigma}
\end{equation}
where $\Sigma_r$ contains the reflecting parts corresponding to $\partial\Omega_r$ and $\partial\Omega_a$ where $|\bolde|\geq \eps$.
With these definitions, and denoting by $\partial_n$ the derivative with respect to $\bxi$ in the direction of the outward normal to $\partial\Omega$, the full mean first passage time $f$ satisfies the PDE system
\bsub\label{eq:MFPT_Dimer_FULL}
\begin{align}
\mathcal{Q}^{\ast}f = \bar{D} \, \Delta_{\boldsymbol{\bxi}}f + D_s ( \Delta_{\boldsymbol{\bolde}}f - \kappa \boldsymbol{\bolde} \cdot \nabla_{\bolde}f) &= -1, && (\bxi,\bolde)\in\Omega\times\mathbb{R}^2, \label{eq:MFPT_Dimer_FULL_a}\\
  f &= 0, && (\bxi,\bolde)\in\Sigma_a, \label{eq:MFPT_Dimer_FULL_b}\\
  \partial_n f &= 0, && (\bxi,\bolde)\in\Sigma_r. \label{eq:MFPT_Dimer_FULL_c}
\end{align}
\esub
The PDE system \eqref{eq:MFPT_Dimer_FULL} is formulated in $2+2 = 4$ dimensions. One quantity of interest is the mean first passage time starting at $\bxi_0$ but averaged over a distribution $\varrho_0(\bolde)$ of initial separations 
\begin{equation}\label{eqn:init_tau}
    \tau(\bxi_0) \,=\, \int_{\mathbb{R}^2} \varrho_0(\bolde )  f(\bxi_0,\bolde ) \, \dd \bolde\,.
\end{equation}
Furthermore, we wish to calculate the global MFPT (GMFPT) which is the average over all starting locations, defined by
\begin{equation}\label{eqn:init_GMFPT}
\overline{\tau} \,=\, \frac{1}{|\Omega|} \int_{\Omega} \tau (\bxi) \, \dd \bxi 
\, = \, \frac{1}{|\Omega|}\int_{\Omega}  \int_{\mathbb{R}^2} \varrho_0(\bolde )  f(\bxi,\bolde ) \, \dd \bolde \, \dd \bxi \, .
\end{equation}
The quantity $\overline{\tau}$ is the analogue of the one-dimensional global MFPT $\tau(\kappa)$ given by~(\ref{globalMFPT}), where the overbar distinguishes it from $\tau(\bxi_0)$ in~\eqref{eqn:init_tau}. It is the broadest measure of capture and depends on the key parameters $\kappa$, $\gamma$ and $\eps$.

\begin{figure}
    \centering
    \includegraphics[width= 0.9\textwidth]{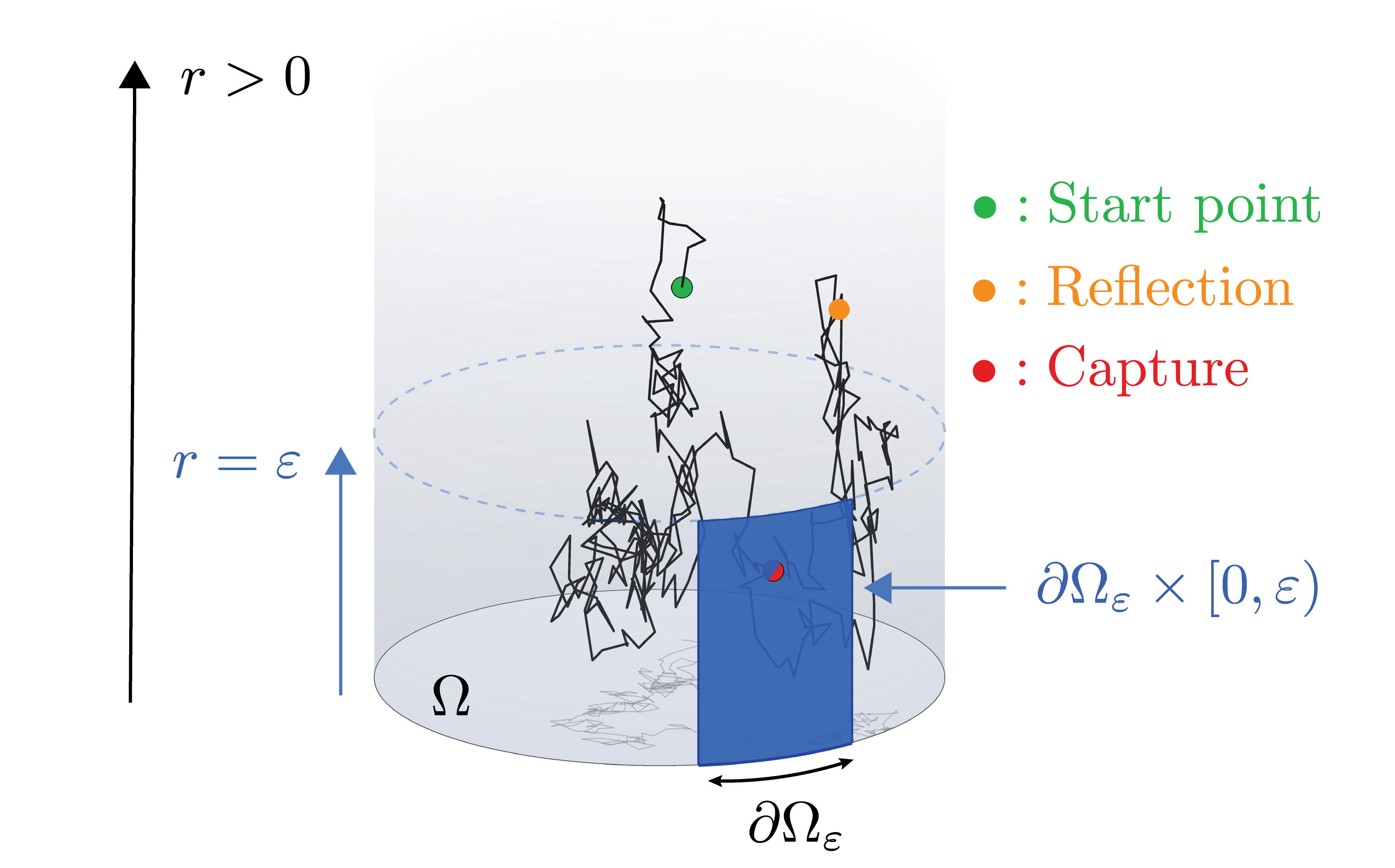}
    \caption{Schematic of the capture problem described by $\eqref{eq:MFPT_Dimer_Reduced}$. \label{fig:MFPT_dimer}}
\end{figure}

We now proceed to give a framework for calculating these quantities. The first step is to reduce the dimensionality to $2+1 = 3$ by adopting a radial coordinate $r = |\bolde|$ for the separation coordinate. In this coordinate system, the separation component of \eqref{eq:MFPT_Dimer_FULL_a} becomes
\begin{align}
\nonumber D_s ( \Delta_{\boldsymbol{\bolde}}f - \kappa \boldsymbol{\bolde} \cdot \nabla_{\bolde}f)&=D_s \left(\frac{\partial^2 f}{\partial r^2} + \Big(\frac{1}{r} - \kappa r\Big)\frac{\partial f}{\partial r}\right) \\[5pt]
 &= \frac{D_s}{w(r)} \frac{\partial}{\partial r}\Big(w(r) \frac{\partial f}{\partial r} \Big), \qquad w(r) = r e^{-\frac{\kappa r^2}{2}},
\end{align}
where the integrating factor satisfies $w'(r)/w(r) = 1/r - \kappa r$. The generalisation to a spatial domain $\Omega\subset\mathbb{R}^d$ is $w'(r)/w(r) = (d-1)/r - \kappa r$. This weight function is (up to normalisation) the stationary density of the radial coordinate $r=|\bolde|$, {\it i.e.}\ the stationary distribution~\eqref{eq:stationary_gap} multiplied by the Jacobian factor $r^{d-1}$. The reduced three-dimensional system is now posed in the semi-infinite cylinder $\Omega\times \{r>0\}$ and satisfies
\bsub\label{eq:MFPT_Dimer_Reduced_f}
\begin{align}
 \bar{D} \, \Delta_{\boldsymbol{\bxi}}f + \frac{D_s}{w(r)} \frac{\partial}{\partial r}\Big(w(r) \frac{\partial f}{\partial r} \Big) &= -1, && \bxi\in\Omega, \ r>0;
 \label{eq:MFPT_Dimer_Reducedf_a}\\[4pt]
  f &= 0, && \bxi \in\partial\Omega_a,\ 0\leq r< \eps, \label{eq:MFPT_Dimer_Reducedf_b}\\[4pt]
  \partial_n f &= 0, && \begin{aligned}[t](\bxi,r) \in {}&\big(\partial\Omega_r\times(0,\infty)\big)\\ &\cup \big(\partial\Omega_{a}\times[\eps,\infty)\big).\end{aligned}\label{eq:MFPT_Dimer_Reducedf_c}
\end{align}
\esub
We introduce the rescaled variable $u(\bxi,r) = \bar{D} f(\bxi,r)$ and the ratio of the diffusivities of the separation and the centre of mass,
\begin{equation}\label{eq:lambda}
\lambda = \frac{D_s}{\bar{D}} = \frac{(D_{\!p}+D_c)^2}{D_{\!p}D_c} = \frac{(1+\gamma)^2}{\gamma} \geq 4.
\end{equation}
The resulting MFPT equations for the dimer system are now given by 
\bsub\label{eq:MFPT_Dimer_Reduced}
\begin{align}
 \Delta_{\boldsymbol{\bxi}}u +  \frac{\lambda}{w(r)}  \frac{\partial}{\partial r}\Big(w(r) \frac{\partial u}{\partial r} \Big) &= -1, && \bxi\in\Omega, \ r>0;
 \label{eq:MFPT_Dimer_Reduced_a}\\[4pt]
  u &= 0, && \bxi \in\partial\Omega_a,\ 0\leq r< \eps, \label{eq:MFPT_Dimer_Reduced_b}\\[4pt]
  \partial_n u &= 0, && \begin{aligned}[t](\bxi,r) \in {}&\big(\partial\Omega_r\times(0,\infty)\big)\\ &\cup \big(\partial\Omega_{a}\times[\eps,\infty)\big).\end{aligned}
  \label{eq:MFPT_Dimer_Reduced_c}
\end{align}
\esub
The system \eqref{eq:MFPT_Dimer_Reduced} is a reduced problem for the MFPT that depends on three key parameters: the window size $\eps$, the ratio of the diffusivities $\lambda$ given by~\eqref{eq:lambda}, and the bond strength $\kappa$ which appears through the weight function $w(r)=r\exp[-\kappa r^2/2]$. A schematic of the reduced problem \eqref{eq:MFPT_Dimer_Reduced} is shown in Figure~\ref{fig:MFPT_dimer}.

For the calculation of $\tau(\bxi_0)$ defined in \eqref{eqn:init_tau} as the average over a distribution of separations, we select the stationary density $\varrho_0(\bolde) = \varrho_s(|\bolde|)$ where from \eqref{eq:stationary_gap} we have in dimension $d=2$ that
\[
\varrho_s(|\bolde|) = \frac{\kappa}{2\pi} e^{-\kappa |\bolde|^2/2}.
\]
Since $f = u/\bar{D}$, we then calculate that
\[
\tau(\bxi_0) \,=\, \frac{\kappa}{2\pi \bar{D}}\int_{\theta = 0}^{2\pi} \int_{r=0}^{\infty} e^{-\kappa r^2 /2} \, u(\bxi_0,r )\, r \, \dd r \, \dd \theta \,=\,\frac{\kappa}{\bar{D}} \int_{r=0}^{\infty}  w(r)\, u(\bxi_0,r)\,  \dd r\,.
\]
The corresponding GMFPT, as defined in \eqref{eqn:init_GMFPT}, is reduced to the integral
\begin{equation}\label{eqn:GMFPT_u}
    \overline{\tau} \,=\, \frac{\kappa}{\bar{D}\,|\Omega|} \int_{\Omega }\int_{r=0}^{\infty} w(r)\, u(\bxi,r)\,  \dd r \,\dd \bxi\,,
\end{equation}
where we note that $\kappa\int_0^\infty w(r)\,\dd r = 1$. The quantity $\bar{D}\,\overline{\tau}$ depends only on $\eps$, $\lambda$ and $\kappa$. We compute it by a finite element discretisation of \eqref{eq:MFPT_Dimer_Reduced} and verify the result against particle simulations of \eqref{eqxiNEP}. Details of these numerical methods are given in Appendix~\ref{app:NEPnumerics}. We now investigate the limits of strong and weak bond strengths.

\subsection{The limit of a strong bond, $\kappa\to\infty$}\label{sec:NEP_largekappa}

\begin{figure}
\centering
\setlength{\subfigcapskip}{1pt}\setlength{\subfigtopskip}{0pt}
\subfigure[$\bar{D}\,\overline{\tau}$ vs $z$.]{\includegraphics[width=0.48\linewidth]{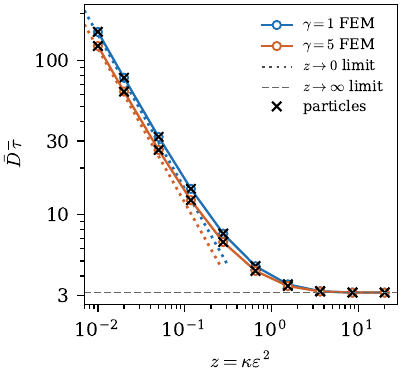}}
\hfill
\subfigure[$z\bar{D}\,\overline{\tau}$ vs $z$.]{\includegraphics[width=0.48\linewidth]{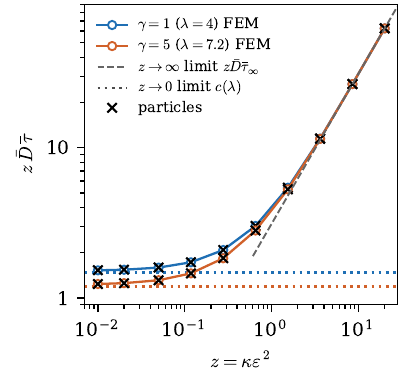}}
\caption{The GMFPT of the dimer narrow escape problem in the unit disk with $\eps = 0.2$, for $\gamma=1$ $(\lambda = 4)$ and $\gamma = 5$ or $1/5$ $(\lambda = 7.2)$. \hfill\break {\rm (a)} $\bar{D}\,\overline{\tau}$ as a function of $z = \kappa\eps^2$. Lines and open circles: finite element method; crosses: particle simulations ($10^6$ trajectories for each of eight step sizes, extrapolated to zero step size); dashed line: the limit $z\to\infty$, given by~$\eqref{eqn:GMFPT_open}$; dotted lines: the leading-order approximation for small $\eps$ and $z$, given by~$\eqref{eqn:GMFPT_smallz}$. \hfill\break {\rm (b)} The scaled GMFPT $z\bar{D}\,\overline{\tau}$, with the same symbols; dotted lines: the leading-order values $c(\lambda)$ for small $\eps$ and $z$, given by~$\eqref{eqn:c_lambda}$; dashed line: the limit $z\bar{D}\,\overline{\tau}_\infty$ as $z\to\infty$. \label{fig:nep_mc_vs_fem}}
\end{figure}

In the limit $\kappa\to\infty$, the stationary distribution of the separation concentrates at $r = 0$. The condition $r<\eps$ is then always satisfied, and the dimer is absorbed every time its centre of mass reaches the window. In this limit, $u$ is independent of $r$ and satisfies the classical narrow escape problem
\begin{equation}\label{eqn:NEP_strong}
\Delta_{\bxi} u = -1, \quad \bxi\in\Omega; \qquad u = 0, \quad \bxi\in\partial\Omega_a; \qquad \partial_n u = 0, \quad \bxi\in\partial\Omega_r,
\end{equation}
so that the dimer behaves as a single particle with diffusivity $\bar{D}$ \cite{Schuss2014}. The asymptotic solution of the problem \eqref{eqn:NEP_strong} for multiple small windows was developed in \cite{Ward:2010:NEP}. For the unit disk with a single window of length $\eps$, the GMFPT in this limit is known exactly~\cite{Caginalp:2012:EP} (see also~\cite{Singer:2006:NEP2} for its expansion as $\eps\to0$),
\begin{equation}\label{eqn:GMFPT_open}
\bar{D}\,\overline{\tau}_\infty = -\log\sin\frac{\eps}{4} + \frac{1}{8}.
\end{equation}
In Figure~\ref{fig:nep_mc_vs_fem}(a) we show numerical values of $\bar{D}\,\overline{\tau}$ as a function of $z=\kappa\eps^2$ for the unit disk with $\eps = 0.2$, for $\gamma=1$ ($\lambda = 4$) and $\gamma = 5$ or $1/5$ ($\lambda = 7.2$). As $z$ decreases, the absorbing window is open for a decreasing fraction of time and the GMFPT increases. This resembles the gated narrow escape problem, where a diffusing particle switches randomly between two states and can exit in only one of them~\cite{Reingruber:2009:GNE}. Here, the role of the gate is played by the separation of the two molecules.

\subsection{The limit of a small window and a weak bond, $\eps\to0$ and $\kappa\eps^2\to0$}\label{sec:NEP_smallkappa}

In the opposite limit $z = \kappa\eps^2\to0$, the separation is rarely smaller than $\eps$. At equilibrium, the separation has the stationary distribution~\eqref{eq:stationary_gap}, and the probability $P_{\!\mbox{\scriptsize eff}} := \mathbb{P}\big[|\bolde|<\eps\big]$ that the dimer is compact enough to be absorbed when its centre of mass reaches the window is, in $d=2$,
\begin{align}
  \nonumber  P_{\!\mbox{\scriptsize eff}} &\,=\, \frac{\kappa}{2\pi}\int_{|\boldsymbol{\eta}|<\eps}\exp\left[ -\frac{\kappa}{2}
|\boldsymbol{\eta}|^2 \right]\, \dd\boldsymbol{\eta}
\,=\, \frac{\kappa}{2\pi} \int_{\theta=0}^{2\pi}\int_{r=0}^{r=\eps} \exp\left[ -\frac{\kappa}{2}
r^2 \right]\, r\, \dd r\, \dd \theta\\
&= 1- \exp\left[ -\frac{\kappa\eps^2}{2}
 \right] \sim \frac{z}{2}, \qquad z\to0. \label{eqn:EffectiveP}
\end{align}
A similar calculation for $d=3$ gives $$ P_{\!\mbox{\scriptsize eff}} \,=\, \mathrm{erf}\Big(\eps\sqrt{\kappa/2}\Big) - \eps \,\sqrt{2\kappa/\pi}\,\exp \! \Big(\!-\kappa\eps^2/2\Big) \,\sim\, \frac{1}{3}\sqrt{2\kappa^3/\pi}\,\eps^3 \qquad \mbox{as} \qquad \eps\to 0.$$ The absorbing set $\Sigma_a$ is therefore small compared with the equilibrium width $\kappa^{-1/2}$ of the separation. To analyse this limit, we divide~\eqref{eq:MFPT_Dimer_FULL_a} by $\bar{D}$ and rescale the separation as $\bolde = \sqrt{\lambda}\,\bolde'$, so that $\Delta_{\bolde} = \lambda^{-1}\Delta_{\bolde'}$ and $\bolde\cdot\nabla_{\bolde} = \bolde'\cdot\nabla_{\bolde'}$. The problem~\eqref{eq:MFPT_Dimer_FULL} becomes
\bsub\label{eq:MFPT_Dimer_rescaled}
\begin{align}
\Delta_{\bxi} f + \Delta_{\bolde'} f - \lambda\kappa\,\bolde'\cdot\nabla_{\bolde'} f &= -\frac{1}{\bar{D}}, && (\bxi,\bolde')\in\Omega\times\mathbb{R}^2, \label{eq:MFPT_Dimer_rescaled_a}\\
f &= 0, && (\bxi,\bolde')\in\Sigma_a^\lambda, \label{eq:MFPT_Dimer_rescaled_b}\\
\partial_n f &= 0, && (\bxi,\bolde')\in\big(\partial\Omega\times\mathbb{R}^2\big)\setminus\Sigma_a^\lambda, \label{eq:MFPT_Dimer_rescaled_c}
\end{align}
\esub
where the absorbing set is now
\begin{equation}\label{eq:Sigma_lambda}
\Sigma_a^\lambda = \partial\Omega_a\times\big\{\bolde'\in\mathbb{R}^2 : |\bolde'|<\eps/\sqrt{\lambda}\big\}.
\end{equation}
Near $\Sigma_a^\lambda$, where $|\bolde'| = {\mathcal O}(\eps)$, the drift term is smaller than the Laplacian by a factor ${\mathcal O}(\lambda\kappa\eps^2) = {\mathcal O}(\lambda z)$, and it can be neglected to leading order as $z\to0$. Hence, in the variables $(\bxi,\bolde')$, equation~\eqref{eq:MFPT_Dimer_rescaled_a} represents isotropic diffusion. We introduce the local variables $\mathbf{x} = (x_1, x_2, \mathbf{s})$, scaled by $\eps$, where $\eps x_1$ is the arc length along $\partial\Omega$ measured from the centre of the window, $\eps x_2$ is the distance from $\partial\Omega$, and $\bolde' = \eps\,\mathbf{s}$. To leading order as $\eps \to 0$, the boundary $\partial\Omega\times\mathbb{R}^2$ becomes the hyperplane $x_2=0$ of $\mathbb{R}^4$, and the absorbing set~\eqref{eq:Sigma_lambda} becomes the flat three-dimensional set
\begin{equation}\label{eq:S_lambda}
S_\lambda = \big\{(x_1, x_2, \mathbf{s})\in\mathbb{R}^4 : x_2 = 0,\ |x_1|<\tfrac12,\ |\mathbf{s}|<\lambda^{-1/2}\big\}
\end{equation}
on the boundary of the half-space $x_2>0$. Within the hyperplane $x_2=0$, with coordinates $(x_1,s_1,s_2)$, the set $S_\lambda$ is a solid circular cylinder of length $1$ along the $x_1$-axis, with a disk of radius $\lambda^{-1/2}$ as its cross-section. Hence, $S_\lambda$ is the product of the rescaled window $|x_1|<1/2$ and the rescaled disk $|\mathbf{s}|<\lambda^{-1/2}$ of separations for which the dimer is absorbed. Since $\lambda\geq 4$ by~\eqref{eq:lambda}, with equality for $\gamma=1$, the radius is at most $1/2$, and the cylinder becomes slender when the protein and the chaperone molecule have very different diffusivities. 

Following the standard argument for small absorbing targets~\cite{Ward:2010:NEP,Schuss2014}, the leading-order GMFPT is then determined by the capacity of $S_\lambda$ and the stationary density of the separation at the target, and we obtain
\begin{equation}\label{eqn:GMFPT_smallz}
\bar{D}\,\overline{\tau} \sim \frac{4\pi|\Omega|}{\lambda\, C(\lambda)\,\kappa\eps^2}, \qquad \eps\to0, \quad z = \kappa\eps^2\to0.
\end{equation}
Here, lengths are measured in units of the size of $\Omega$. Replacing $\partial\Omega$ by a flat boundary introduces a relative error ${\mathcal O}(\eps)$ in~\eqref{eqn:GMFPT_smallz}. Moreover, if $\kappa$ is so small that the width $\kappa^{-1/2}$ of the separation distribution is much larger than the size of $\Omega$, then the problem is effectively two-dimensional far from the target, which adds the term $\log[1/(\lambda\kappa)]/(2\lambda\kappa)$ to $\bar{D}\,\overline{\tau}$. The approximation~\eqref{eqn:GMFPT_smallz} therefore also requires $\eps^2\log[1/(\lambda\kappa)]\to0$, and it is not the limit $\kappa\to0$ for a fixed window size $\eps$. The constant $C(\lambda)$ is the Newtonian capacity of $S_\lambda$ in $\mathbb{R}^4$. It is defined through the solution $\phi(\mathbf{x})$, $\mathbf{x}\in\mathbb{R}^4$, of the exterior problem
\begin{equation}\label{eqn:capacity}
\Delta_{\mathbf{x}}\,\phi = 0, \quad \mathbf{x}\in\mathbb{R}^4\setminus S_\lambda; \qquad
\phi = 1, \quad \mathbf{x}\in S_\lambda; \qquad
\phi \sim \frac{C(\lambda)}{4\pi^2|\mathbf{x}|^2}, \quad |\mathbf{x}|\to\infty,
\end{equation}
with $S_\lambda$ given by~\eqref{eq:S_lambda}, and $1/(4\pi^2|\mathbf{x}|^2)$ is the free-space Green's function of the Laplacian in $\mathbb{R}^4$. By symmetry, $\partial_{x_2}\phi = 0$ on $\{x_2=0\}\setminus S_\lambda$, so that the restriction of $\phi$ to the half-space $x_2>0$ solves the corresponding problem with a reflecting boundary, as required near $\partial\Omega$. A similar reduction arises for the time until an interval is cleared of $N$ independent particles diffusing in one dimension, whose mean is determined, to leading order, by the Newtonian capacity of a hypercube in $\mathbb{R}^N$~\cite{Newby:2016:FPT}. We compute $C(\lambda)$ with a walk-on-spheres method, described in Appendix~\ref{app:capacity}. Since $\lambda\bar{D} = D_s$, the limit~\eqref{eqn:GMFPT_smallz} can be written as $\overline{\tau}\sim 4\pi|\Omega|/(D_s\,C(\lambda)\,\kappa\eps^2)$, so that for small windows and weak bonds the capture time grows like $1/\kappa$. For the unit disk, $|\Omega| = \pi$, and~\eqref{eqn:GMFPT_smallz} becomes $\bar{D}\,\overline{\tau}\sim c(\lambda)/z$, where
\begin{equation}\label{eqn:c_lambda}
c(\lambda) = \frac{4\pi^2}{\lambda\, C(\lambda)}.
\end{equation}
In Figure~\ref{fig:nep_mc_vs_fem}(a), the numerical results are close to this approximation for small $z$; they remain above it by a relative amount ${\mathcal O}(\eps)$, which is about $4\%$ at $z=0.01$ for $\eps=0.2$. Figure~\ref{fig:nep_mc_vs_fem}(b) shows the scaled GMFPT $z\bar{D}\,\overline{\tau}$. For the unit disk, the approximation~\eqref{eqn:GMFPT_smallz} gives $z\bar{D}\,\overline{\tau}\to c(\lambda)$ as $\eps\to0$ and $z\to0$, with $c(\lambda)$ given by~\eqref{eqn:c_lambda}, while $z\bar{D}\,\overline{\tau}\sim z\bar{D}\,\overline{\tau}_\infty$ as $z\to\infty$.

\section{Discussion}\label{sec7}

In this paper, we have introduced and derived the governing equations for the motion of a dimer, consisting of a protein $P$ bound to a chaperone molecule $C$ by a harmonic bond, searching for a target site $B$ (Section~\ref{sec2}). The dynamics of the dimer are determined by three key parameters: the bond strength $\kappa$ defined in~(\ref{defkappa}), the relative mobility $\gamma = D_{\!p}/D_c$ of the protein and the chaperone molecule defined in~(\ref{gammadef}), and the affinity $K_a=k_b/k_u$ of the chaperone molecule towards the target defined in~(\ref{affKa}). Writing the dynamics in terms of the centre of mass $\xi$ and the separation $\eta$ of the dimer reduces the problem to the diffusion of the centre of mass with the reduced diffusivity $\bar{D} = D_{\!p} D_c/(D_{\!p}+D_c)$, coupled to an Ornstein--Uhlenbeck process for the separation.

We then analysed the structure of the mean first passage time (MFPT) in one dimension as a function of these parameters. When the chaperone molecule has no affinity towards the target ($K_a=0$, Section~\ref{sec3}), we observe numerically that the global MFPT satisfies $\tau(\kappa)\ge\tau(0)$, so that dimerisation slows the capture of the protein. For small chaperone molecules, $\gamma<\gamma^*\approx0.29$, the global MFPT is maximised at an intermediate bond strength $\kappa_{\max}$, while for $\gamma>\gamma^*$ it increases monotonically towards its strong-bond limit $\tau_\infty$, which we derived in Section~\ref{sec31}; the threshold $\gamma^*$ is the zero of the coefficient of the first correction to $\tau_\infty$. When the chaperone molecule binds irreversibly to the target ($K_a=\infty$, Section~\ref{sec4}), the bound chaperone molecule pulls the protein towards the target. If the chaperone molecule starts bound to the target, the global MFPT satisfies $\tau^0(\kappa)<\tau(0)$ for all $\kappa>0$. If the chaperone molecule is initially uniformly distributed, then the global MFPT has a minimum, below the MFPT $\tau(0)$ of the free protein, at an intermediate, optimal bond strength (Figure~\ref{fig:Kainf}). This minimum is pronounced for $\gamma<1$ and disappears for $\gamma\gtrsim11.6$. For finite affinity $0<K_a<\infty$, the MFPT decreases monotonically from its value for $K_a=0$ to approximately its value for $K_a=\infty$ as $K_a$ increases, so that a higher affinity of the chaperone molecule towards the target promotes faster capture of the protein.

Finally, we introduced and derived the MFPT framework for search problems in higher dimensions with small targets (Section~\ref{sec:NEP_MFPT}). For a dimer in a two-dimensional domain with an absorbing window of length $\eps\ll1$ on the boundary, the MFPT satisfies an elliptic problem in four dimensions, posed in the product of the physical domain for the centre of mass and the plane of separations. Its solution depends on the bond strength through the combination $z=\kappa\eps^2$, which compares the size of the dimer with the size of the target. For a strong bond, $z\to\infty$, the dimer behaves as a single particle with diffusivity $\bar{D}$, and the MFPT is given by the classic narrow escape result~(\ref{eqn:GMFPT_open}). For a small window and a weak bond, $\eps\to0$ and $z\to0$, the separation of the protein and the chaperone molecule is rarely smaller than $\eps$, as required for capture, and the MFPT grows like $1/\kappa$ according to~(\ref{eqn:GMFPT_smallz}), with a prefactor determined by the Newtonian capacity $C(\lambda)$ of a flat set in $\mathbb{R}^4$. Both limits are consistent with numerical solutions computed with the finite element method and with particle simulations (Figure~\ref{fig:nep_mc_vs_fem}).

\section*{Acknowledgments}
A.~E.~Lindsay was supported by NSF grant DMS-2052636 and by the NSF--Simons National Institute for Theory and Mathematics in Biology (NITMB) via grants from the National Science Foundation (DMS-2235451) and the Simons Foundation (MP-TMPS-00005320). AEL gratefully acknowledges correspondence with the authors of {\tt jaxhps} and their assistance with implementation of the HPS solver..

The authors used Claude (Claude Opus 5.6) to assist with drafting and editing parts of the text, checking derivations, and writing code for the numerical computations and figures. The authors reviewed and verified all of this material and take full responsibility for the content of the article.

\appendix

\section{Numerical methods for the dimer narrow escape problem}\label{app:NEPnumerics}

We describe two independent methods for computing the GMFPT~\eqref{eqn:GMFPT_u}. The first is a finite element discretisation of the reduced problem~\eqref{eq:MFPT_Dimer_Reduced}; the second is a particle simulation of the SDEs~\eqref{eqxiNEP}. Throughout, $\Omega$ is the unit disk and the absorbing window $\partial\Omega_a$ is the boundary arc $|\theta|<\eps/2$ of length $\eps$. We work with the scaled time $\hat t = \bar{D} t$, in which the MFPT is $u = \bar{D} f$. The parameters are then $\eps$, $\lambda=(1+\gamma)^2/\gamma$ and $z = \kappa\eps^2$, and we write
\begin{equation}\label{eqn:ubar}
\bar u = \bar{D}\,\overline{\tau} = \frac{1}{|\Omega|\,W}\int_\Omega\int_0^\infty w(r)\, u(\bxi,r)\,\dd r\,\dd\bxi,
\qquad W = \int_0^\infty w(r)\,\dd r = \frac{1}{\kappa}.
\end{equation}
All computations use $\eps = 0.2$.

\subsection{Finite element method solution of the 2D dimer narrow escape problem}

Multiplying~\eqref{eq:MFPT_Dimer_Reduced_a} by $w(r)$ and a test function and integrating over $\Omega\times(0,r_{\max})$ gives a symmetric weak form in which the zero-flux conditions are natural. The separation coordinate is truncated at $r_{\max}=5/\sqrt{\kappa}$, beyond which $w$ is negligible. We use piecewise linear (P1) elements in each variable separately, with nodal basis functions $\chi_j$, $j=1,\ldots,N_x$, on a triangulation of $\Omega$ with $N_x$ nodes, and $\psi_i$, $i=1,\ldots,N_r$, on a grid of $N_r$ nodes in $[0,r_{\max}]$:
\begin{itemize}
\item in $\bxi$, P1 triangles on $\Omega$, giving the $N_x\times N_x$ stiffness and mass matrices $(K_x)_{jk} = \int_\Omega \nabla\chi_j\cdot\nabla\chi_k\,\dd\bxi$ and $(M_x)_{jk} = \int_\Omega \chi_j\chi_k\,\dd\bxi$, and the load vector $(b_x)_j = \int_\Omega \chi_j\,\dd\bxi$;
\item in $r$, P1 elements weighted by $w$, giving the $N_r\times N_r$ matrices $(K_r)_{il} = \int_0^{r_{\max}} w\,\psi_i'\psi_l'\,\dd r$ and $(M_r)_{il} = \int_0^{r_{\max}} w\,\psi_i\psi_l\,\dd r$, and $(b_r)_i=\int_0^{r_{\max}} w\,\psi_i\,\dd r$, evaluated by six-point Gauss quadrature on each element.
\end{itemize}
The discrete system on the tensor-product space is then
\begin{equation}\label{eqn:FEM_kron}
\big(K_x\otimes M_r + \lambda\, M_x\otimes K_r\big)\,\mathbf{U} = b_x\otimes b_r,
\end{equation}
where $\mathbf U\in\mathbb{R}^{N_xN_r}$ contains the nodal values $U_{ij}$ of the solution at the $i$th $r$-node and the $j$th node of the triangulation, with $\mathbf U=0$ on the product of the window nodes and the $r$-nodes with $r\le\varepsilon$, as in~\eqref{eq:MFPT_Dimer_Reduced_b}.

\begin{figure}
\centering
\includegraphics[width=\textwidth]{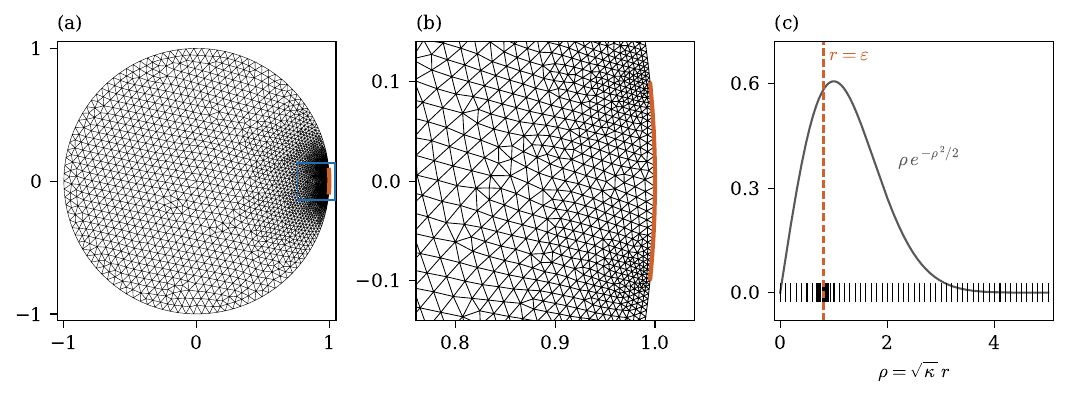}
\caption{Illustration of the meshes used for Figure~\ref{fig:nep_mc_vs_fem} ($\eps=0.2$). \hfill\break {\rm (a)} Triangulation of the unit disk generated by Gmsh with the graded element size $h(\bxi)$, here with $h_{\max}=0.06$, $h_{\min}=4\times10^{-3}$, $h_{\rm band}=1.25\times10^{-2}$ and $g=0.075$ ($2428$ nodes); the window $\partial\Omega_a$ is shown in orange. The mesh used in the computations ($h_{\max}=0.05$, $h_{\min}=10^{-4}$, $h_{\rm band}=10^{-3}$, $g=0.05$) has $15492$ nodes and $30394$ triangles. \hfill\break {\rm (b)} Enlargement of the boxed region in panel~{\rm (a)}, near the window. \hfill\break {\rm (c)} The grid in $\rho=\sqrt{\kappa}\,r$ for $z=0.652$, refined on either side of the gate $r=\eps$ (dashed line), here with spacing $0.1$ and initial refinement spacing $0.02$ ($62$ nodes; $424$ nodes in the computations), together with the weight $\rho\,e^{-\rho^2/2}$. \label{fig:nep_mesh}}
\end{figure}

The solution is singular at the two endpoints of the window, and the edge $r=\eps$ of the absorbing set runs along the whole window. The triangulation of $\Omega$ is therefore graded, with target element size
\[
h(\bxi) = \min\big(h_{\max},\ h_{\min} + g\,d_{\rm end}(\bxi),\ h_{\rm band} + g\,d_{\rm win}(\bxi)\big),
\]
where $d_{\rm end}$ is the distance to the nearer window endpoint and $d_{\rm win}$ the distance to the window. Examples of the meshes produced with this method are shown in Figure~\ref{fig:nep_mesh}. We take $h_{\max}=0.05$, $h_{\min}=10^{-4}$, $h_{\rm band} = 10^{-3}$ and grading $g=0.05$. The triangulation is generated by Gmsh~\cite{Geuzaine:2009:GMSH}, using its frontal-Delaunay algorithm with $h(\bxi)$ prescribed as a background size field, and contains a node at the centre of the disk. In the scaled variable $\rho=\sqrt{\kappa}\,r$, the $r$-grid is uniform with spacing $0.0125$ on $[0,5]$, with additional geometric refinement (initial spacing $2.5\times10^{-4}$, ratio $1.35$) on either side of the gate $\rho = \sqrt{z}$. The system~\eqref{eqn:FEM_kron} is solved by the conjugate gradient method, preconditioned by an incomplete Cholesky factorisation, to a relative residual of $10^{-10}$. With lumped nodal areas $a_j$ of the triangulation, the integral~\eqref{eqn:ubar} is approximated by
\[
\bar u \approx \frac{\displaystyle\sum_{i=1}^{N_r}\sum_{j=1}^{N_x}(b_r)_i\,U_{ij}\,a_j}{\displaystyle\Bigg(\sum_{i=1}^{N_r} (b_r)_i\Bigg)\Bigg(\sum_{j=1}^{N_x} a_j\Bigg)}.
\]

\subsection{Particle simulations}

In the scaled time, the SDEs~\eqref{eqxiNEP} become
\[
\dd\bxi = \sqrt{2}\,\dd\mathbf{W}_{\!\xi},\qquad
\dd\bolde = -\lambda\kappa\,\bolde\,\dd \hat t + \sqrt{2\lambda}\,\dd\mathbf{W}_{\!\eta},
\]
so that $\bolde$ is an Ornstein--Uhlenbeck process with stationary distribution $\varrho_s$, the normal distribution with mean zero and covariance $\kappa^{-1}I$. A trajectory is absorbed at the first time that $\bxi\in\partial\Omega_a$ with $|\bolde|<\eps$; otherwise $\bxi$ is reflected at $\partial\Omega$ by $\bxi\mapsto(2-|\bxi|)\,\bxi/|\bxi|$. Each trajectory starts with $\bxi$ uniform in $\Omega$ and $\bolde$ drawn from $\varrho_s$, so that the sample mean of the absorption times estimates $\bar u$ directly.

The centre of mass is advanced by exact Gaussian increments of standard deviation $s=\sqrt{2\Delta\hat t}$, with a step that depends on the distance $d = 1-|\bxi|$ to the boundary,
\[
s = \min\big(s_{\max},\ \max(h,\ d/5)\big),\qquad s_{\max} = 0.05.
\]
Away from the boundary the increments are exact and the large steps introduce no bias; within a distance $5h$ of the boundary the step is $h$, which controls the discretisation error. The separation only affects the dynamics when $\bxi$ lies on the window, so $\bolde$ is updated only then, using the exact transition of the Ornstein--Uhlenbeck process over the time $\Delta$ elapsed since its previous update,
\[
\bolde \mapsto a\,\bolde + \sqrt{(1-a^2)/\kappa}\;\mathbf{n},\qquad a = e^{-\lambda\kappa\Delta},
\]
where $\mathbf n$ is a vector of independent standard normal random variables. For a step near the window that starts and ends inside $\Omega$ with $|\bolde|<\eps$, absorption during the step is accepted with the Brownian bridge probability $\exp(-d_0 d_1/\Delta\hat t)$, where $d_0$ and $d_1$ are the distances to the boundary at the start and end of the step. For each parameter set we simulate $10^6$ trajectories at each of the eight step sizes $h/\eps = 0.0125k$, $k = 1,\dots,8$. The remaining error is linear in $h$, and a weighted least-squares fit gives the extrapolated value $\bar u(h\to0)$.

\subsection{Walk-on-spheres estimate of the capacity $C(\lambda)$}\label{app:capacity}

We compute the capacity defined by~\eqref{eqn:capacity} with Brownian walkers in $\mathbb{R}^4$, using the walk-on-spheres method~\cite{Muller:1956:WOS}. Monte Carlo methods of this type are well established for computing the capacity and related diffusion-limited quantities of objects in free space~\cite{Zhou:1994:BDA,Given:1997:FPA,Mascagni:2004:RWB,Hwang:2010:MCC,lindsay2024KMC}. Let $\phi(\mathbf{x})$ be the probability that a Brownian motion started at $\mathbf{x}$ ever hits $S_\lambda$. This function solves~\eqref{eqn:capacity}. For any sphere $|\mathbf{x}| = R$ that encloses $S_\lambda$, the average of $1/(4\pi^2|\mathbf{x}-\mathbf{y}|^2)$ over the sphere equals $1/(4\pi^2R^2)$ for every $\mathbf{y}\in S_\lambda$. Writing $\phi$ as a single-layer potential, the average of $\phi$ over the sphere is therefore exactly $C(\lambda)/(4\pi^2R^2)$, so that
\[
C(\lambda) = 4\pi^2R^2\,\mathbb{P}\big(\text{a Brownian motion started uniformly on } |\mathbf{x}| = R \text{ hits } S_\lambda\big).
\]
We take $R = 1$. Since $S_\lambda$ lies in the hyperplane $x_2 = 0$ and $\phi$ is even in $x_2$, each walker is followed through a sequence of exact jumps, alternating between jumps to the hyperplane and walk-on-spheres steps centred on it. This approach was developed for absorbing sets on a plane in $\mathbb{R}^3$~\cite{BL2018,Bernoff:2018:BHC} and applied to a flat four-dimensional set in $\mathbb{R}^5$ in~\cite{Plunkett:2021:BBR}:
\begin{itemize}
\item (Project on plane $x_2 = 0$). From a point at height $a = |x_2|>0$, the walker jumps to its first hitting point of the hyperplane $x_2=0$. The displacement within the hyperplane has the Poisson kernel of the half-space, proportional to $a/(a^2+\varrho^2)^2$, where $\varrho$ is the distance from the foot of the perpendicular. It is sampled by setting $\varrho = a\tan\vartheta$, with $\vartheta\in[0,\pi/2)$ distributed with density proportional to $\sin^2\vartheta$, and choosing a uniformly distributed direction.
\item (Test for capture). If the hitting point lies within a distance $10^{-8}$ of $S_\lambda$, the walker is absorbed. Otherwise it jumps to a uniformly distributed point on the sphere in $\mathbb{R}^4$ centred at the hitting point, whose radius is the distance to $S_\lambda$, and $x_2$ is replaced by $|x_2|$.
\item (Reinsertion) If the hitting point $\mathbf{y}$ satisfies $|\mathbf{y}|>4$, the walker returns to the ball $|\mathbf{x}|<1$ with probability $1/|\mathbf{y}|^2$, and otherwise escapes to infinity. A returning walker re-enters at a point on $|\mathbf{x}|=1$ distributed with the exterior harmonic measure, which is sampled by rejection.
\end{itemize}

\begin{figure}[htbp]
\centering
\includegraphics[width=0.55\textwidth]{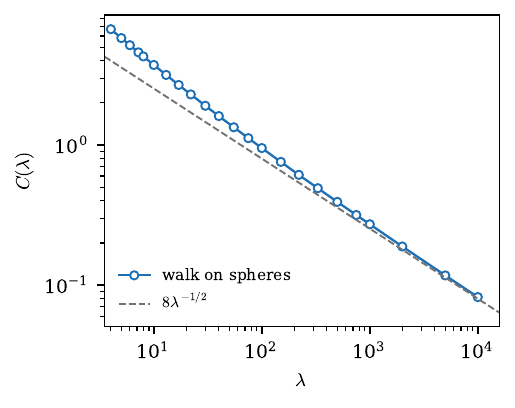}
\caption{The capacity $C(\lambda)$ of the set $S_\lambda$ in $\mathbb{R}^4$, computed with the walk-on-spheres method, with $10^8$ walkers for each $\lambda$. The dashed line shows the slender-cylinder limit $C(\lambda)\sim8\lambda^{-1/2}$ as $\lambda\to\infty$.}
\label{fig:capacity}
\end{figure}

Figure~\ref{fig:capacity} shows $C(\lambda)$ for $4\le\lambda\le10^4$, computed with $10^8$ walkers for each value of $\lambda$. The capacity decreases monotonically as $\lambda$ increases. For $\lambda\gg1$, the cylinder $S_\lambda$ is slender. Near its axis, $\phi$ is then approximately the potential of a uniform line density $q$, which is $q/(4\pi\varrho)$ at a distance $\varrho$ from the axis. Matching this with the potential near a disk of radius $\lambda^{-1/2}$ in $\mathbb{R}^3$, whose capacity is $8\lambda^{-1/2}$, gives $q = 8\lambda^{-1/2}$ and hence $C(\lambda)\sim 8\lambda^{-1/2}$ as $\lambda\to\infty$. The computed values approach this limit slowly.

\bibliographystyle{siamplain}
\bibliography{references}

\end{document}